\documentclass[11pt]{article}
\usepackage[a4paper,margin=27mm]{geometry}
\usepackage{amsmath,amssymb,amsthm,hyperref}
\numberwithin{equation}{section}
\hypersetup{colorlinks=true,linkcolor=blue,urlcolor=blue,citecolor=blue,pdftitle={Sharp Adams concentration levels on smooth bounded domains and optimal stability powers on balls},pdfauthor={Wenjing Chen and Shengbing Deng}}
\newtheorem{theorem}{Theorem}[section]
\newtheorem{proposition}[theorem]{Proposition}
\newtheorem{lemma}[theorem]{Lemma}
\theoremstyle{remark}\newtheorem{remark}[theorem]{Remark}
\title{Sharp Adams concentration levels on smooth bounded domains\\ and optimal stability powers on balls}
\author{Wenjing Chen and Shengbing Deng\\
School of Mathematics and Statistics\\
Southwest University, Chongqing 400715, People's Republic of China\\
\texttt{wjchen@swu.edu.cn}, \texttt{shbdeng@swu.edu.cn}}
\date{}
\begin{document}\maketitle
\begin{abstract}
Let $\Omega\subset\mathbb R^{2m}$ be smooth and bounded, $m\ge2$.
At the critical Adams exponent $\beta_m$ the concentration level is
\[
 \begin{aligned}
 C_0(\Omega)&:=\sup_{\substack{u_j\rightharpoonup0\ \mathrm{in}\ H_0^m(\Omega)\\
              \langle(-\Delta)^m u_j,u_j\rangle\le1}}
       \limsup_{j\to\infty}\int_\Omega e^{\beta_m u_j^2}\,dx\\
 &=|\Omega|+\frac{|S^{2m}|}{2^{2m}}
   \exp\left(\beta_m\max_\Omega R_\Omega+
         m\sum_{j=m}^{2m-1}\frac1j\right),
 \end{aligned}
\]
where $R_\Omega$ is the diagonal regular part of the Dirichlet Green function.
Orthogonal corrections on nested domains give the sharp pointwise
excess, which vanishes to order $2m$ at the boundary.
At each interior pole we construct a concentrating sequence and
expand the integral to any fixed order. At a maximum of $R_\Omega$ the positive
first correction shows that the critical supremum exceeds $C_0(\Omega)$.

On balls we determine the scale and derivative profile of radial
weakly null sequences at this level. The optimal stability power is
two except possibly at finitely many exponents. At a degenerate extremal
the energy along the multiplier branch has odd contact order $k\ge3$.
The optimal local power is $k+1$, and the constrained spectral gap
vanishes with exponent $(k-1)/k$.
\end{abstract}



\section{Introduction}\label{secintro}
Let $n=2m$, $m\ge2$, and let $\Omega\subset\mathbb R^n$ be smooth
and bounded. On $H=H_0^m(\Omega)$ use the energy inner product
\[
 \langle u,h\rangle_H=\int_\Omega D_m u\cdot D_m h\,dx,
 \qquad D_m=\begin{cases}
 \Delta^{m/2},&m\ \text{even},\\
 \nabla\Delta^{(m-1)/2},&m\ \text{odd}.
 \end{cases}
\]
Let $P=(-\Delta)^m:H\to H^*$ with homogeneous Dirichlet traces
of orders $0,\ldots,m-1$. Set
\[
 X=\{u\in H:\|u\|_H\le1\},\qquad
 \beta_m=m(2m-1)!|S^{2m}|.
\]
Here $|S^{2m}|$ denotes the area of the unit sphere in $\mathbb R^{2m+1}$.
For $0<\beta\le\beta_m$ define
\[
 \begin{aligned}
 J_\beta(u)&=\int_\Omega e^{\beta u^2}\,dx, &
 S_\beta&=\sup_{u\in X}J_\beta(u), &
 \mathcal M_\beta&=\{v\in X:J_\beta(v)=S_\beta\},\\
 \delta_\beta(u)&=S_\beta-J_\beta(u), &
 d_\beta(u)&=\inf_{v\in\mathcal M_\beta}\|u-v\|_H .
 \end{aligned}
\]

Trudinger \cite{Trudinger} proved exponential integrability in dimension two.
Moser \cite{Moser} found the sharp exponent. Adams \cite{Adams}
extended the result to higher derivatives.
At the critical exponent, Carleson--Chang and Flucher
\cite{CarlesonChang,Flucher} compared the supremum with the
concentration level to obtain planar extremals.
For the full Dirichlet problem, Lu--Yang \cite{LY} proved attainment
in dimension four and DelaTorre--Mancini \cite{DM} in dimension $2m$.
Strict increase under amplitude scaling gives $\|v\|_H=1$ for every
$v\in\mathcal M_\beta$.

For a nonzero weak limit, concentration compactness gives uniform
integrability \cite{Lions,doOMacedo,Nguyen}. For a zero weak limit put
\[
 C_0(\Omega)=\sup_{\substack{u_j\in X\\ u_j\rightharpoonup0\ \mathrm{in}\ H}}
          \limsup_{j\to\infty}J_{\beta_m}(u_j).
\]
Oliveira and Macedo \cite{OM} proved an upper bound for higher-order
concentration. In the blow-up analysis of subcritical maximizers
\cite{LY,DM}, the threshold depends on the regular part of the
Green function. We ask whether the same threshold bounds every weakly
null sequence and whether the bound is sharp at each prescribed pole.

For the polyharmonic Brezis--Merle inequality, do \'O, Sani and Silva
\cite{doOSaniSilva} optimize a Green integral for $L^1$ data and
probability measures. Their critical asymptotics select maxima of the
Robin function. Here the constraint is $\|u\|_H\le1$ and the exponent
is quadratic in $u$. We normalize the Dirichlet Green function by
\[
 PG_\Omega(\cdot,p)=\delta_p,\qquad
 G_\Omega(x,p)=\frac n{\beta_m}\log\frac1{|x-p|}+R_\Omega(p)+o(1)
 \quad(x\to p).
\]
Put $H_k=\sum_{\ell=1}^k1/\ell$ and
\[
 I_0=-m(H_{2m-1}-H_{m-1}),\qquad K_m^*=2^{-n}|S^n|e^{-I_0}.
\]

\begin{theorem}[Concentration on a smooth bounded domain]\label{domainlevel}
Let $u_j\in X$ converge weakly to zero in $H$.
Every nonzero weak limit of $(e^{\beta_m u_j^2}-1)\,dx$ on
$\overline\Omega$ equals $c\delta_p$ with
\[
 p\in\Omega,\qquad 0<c\le K_m^*e^{\beta_m R_\Omega(p)}.
\]
For each $p\in\Omega$ there is such a sequence with equality.
If $t=\operatorname{dist}(p,\partial\Omega)\to0$, the sharp excess satisfies
\[
 K_m^*e^{\beta_m R_\Omega(p)}
 =K_m^*e^{-mH_{m-1}}(2t)^n(1+O(t)).
\]
The function $R_\Omega$ attains its maximum in $\Omega$, and
\[
 C_0(\Omega)=|\Omega|+K_m^*\exp\bigl(\beta_m\max_\Omega R_\Omega\bigr)
 < S_{\beta_m}.
\]
If $0<\beta_j\le\beta_m$, $\beta_j\to\beta_m$ and
$\delta_{\beta_j}(v_j)\to0$ for $v_j\in X$, then some subsequence
converges strongly in $H$ to a critical extremal.
For $v_j\in\mathcal M_{\beta_j}$ the sequence is bounded in $L^\infty$
and the multipliers converge along this subsequence.
For some $c>0$ and finite $p\ge2$,
\[
 \delta_{\beta_m}(u)\ge c\,d_{\beta_m}(u)^p\qquad(u\in X).
\]
\end{theorem}

The sequence in Theorem \ref{domainlevel} need not solve an equation.
Suppose its excess measures $\xi_j=(e^{\beta_m u_j^2}-1)\,dx$
have a nonzero limit. By averaging the Green function of an enclosing
ball over level sets, we find signed heights $t_j$ and sets
$V_j\subset\Omega$ with
\[
 |t_j|\to\infty,\qquad \xi_j(\Omega\setminus V_j)\to0,\qquad
 \|u_j/t_j-1\|_{L^\infty(V_j)}\to0 .
\]
For the upper bound we add an orthogonal correction on an enclosing
ball. For the lower bound we correct a radial test on an interior ball.
Only the Green functions on balls need to be positive.
The radial reduction uses the symmetry of maximizers for finite
Taylor polynomials with modified low-order terms. Compactness of
critical maximizing sequences follows from the strict gap.

At $\alpha=0$ the threshold in \cite[(4.36) and Proposition 5.3]{DM}
is therefore the exact level over all weakly null sequences.
The exterior Green term already appears in \cite[(5.16)]{DM}.
For our test family, let $\rho$ denote the core radius and set
$D=n\log(1/\rho)+I_0+\beta_m R_\Omega(p)$. Proposition \ref{domaintrial}
computes every coefficient of the expansion in $D^{-1}$.
The coefficient of $D^{-j}$ is the sum of two moments divided by $j!$.
The inner region contributes the centered moment of order $2j$
of the radial profile times the pointwise excess. The outer region
contributes $\int_\Omega(\beta_m G_\Omega(x,p))^{2j}\,dx$.

For the remaining statements let $B^d$ be the unit ball in
$\mathbb R^d$ and take $\Omega=B=B^{2m}$. Write $C_0=C_0(B)$ and let
$C_{0,\mathrm{rad}}$ denote the supremum restricted to radial sequences.
If $B_R(a)$ has radius $R$ and center $a$, set $Tu(y)=u(a+Ry)$. Then
\[
 \|Tu\|_{H_0^m(B)}=\|u\|_{H_0^m(B_R(a))},\qquad
 \int_{B_R(a)}e^{\beta u^2}\,dx=R^{2m}J_\beta(Tu).
\]

\begin{theorem}[Critical concentration on a ball]\label{allballlevel}
For every $m\ge2$,
\[
 \frac{C_0}{|B|}=\frac{C_{0,\mathrm{rad}}}{|B|}
 =1+\frac{2}{\binom{2m}{m}}\exp\{m(H_{2m-1}-2H_{m-1})\}
 <\frac{S_{\beta_m}}{|B|}.
\]
Every maximizing sequence at $\beta_m$ is precompact in $H$.
For $m=2$ one has $C_0/|B|=1+e^{-1/3}/3<5/4<S_{32\pi^2}/|B|$.
\end{theorem}

For profiles arising from critical points of planar exponential
functionals see \cite{AdimurthiStruwe,ManciniMartinazzi}. Ben Ayed and
Zghal \cite{BZ} studied loss of compactness in the radial Orlicz embedding
on $\mathbb R^4$. On $B^{2m}$ the limiting value of the integral fixes
the radial profile up to a translation in logarithmic coordinates.

\begin{theorem}[Profile and radius at the concentration level]\label{mainradialcritical}
Let $u_j\in X$ be radial, $u_j\rightharpoonup0$ in $H$ and
$J_{\beta_m}(u_j)\to C_0$. Set
\[
 z_j(s)=\sqrt{\beta_m}\,u_j(e^{-s/(2m)}),\qquad
 \phi_0(t)=t-m\log(1+e^{t/m}).
\]
For large $j$ the first crossing
\[
 a_j=\inf\{s\ge4:z_j(s)^2\ge s-2\log s\}
\]
is finite and $a_j\to\infty$. There exist
$b_j=2\log a_j+o(\sqrt{\log a_j})$ such that, with $A_j=z_j(a_j)$,
\[
 A_j^2=a_j-2\log a_j,\qquad
 A_j z_j'(a_j)\to1,\qquad a_j(1-\|u_j\|_H^2)\to0 .
\]
Moreover,
\[
 A_j\bigl[z_j(a_j+b_j+\,\cdot\,)-z_j(a_j+b_j)\bigr]
 \longrightarrow\phi_0-\phi_0(0)
 \quad\text{in }H^m_{\mathrm{loc}}(\mathbb R).
\]
The crossing radius $r_j$ and the core radius $\rho_j$ satisfy
\[
 r_j=e^{-a_j/(2m)},\qquad \rho_j=e^{-(a_j+b_j)/(2m)},\qquad
 \frac{\rho_j}{r_j}=a_j^{-1/m+o(1)}.
\]

For $f(s)=1-(1-e^{-s/m})^{m-1}$ we have
\[
 \|A_jz_j'+f-\phi_0'(\cdot-a_j-b_j)\|_{H^{m-1}(0,\infty)}\to0 .
\]
\end{theorem}

For fixed $\beta$, what is the least $p$ for which
$\delta_\beta\ge c_\beta d_\beta^p$ holds on $X$?
Bianchi--Egnell \cite{BianchiEgnell} derived a quadratic Sobolev
remainder from compactness and the second variation.
See \cite{BWW,ChenFrankWeth,FigalliZhang} for higher-order,
fractional and nonlinear estimates. The first spectral gap need
not give the best global constant \cite{Konig}.

On the disk, Andrade et al.\ \cite{A} state a quadratic
Trudinger--Moser estimate throughout the admissible range.
Li and Sun \cite{LS} proved uniqueness up to sign and nondegeneracy
at the critical exponent. Their Remark 7.8 discusses the radial
argument in \cite{A} at this endpoint. For power weights on the disk,
Guo and Liu \cite[Theorem 1.6]{GuoLiu} proved finiteness of the
exceptional parameters. Their criterion uses the derivative of the
energy with respect to the central value. On smooth planar domains
Guo and Liu \cite[Theorem 1.2]{GuoLiu} found that the leading global
coefficient at small exponents is half the local one.
Theorem \ref{small} gives the corresponding asymptotic on $B^{2m}$.

For $m\ge2$, a regular radial solution has $m$ initial data,
$(\Delta^jv(0))_{0\le j<m}$.
Explicit solutions give the linearized modes for some weighted
fourth-order equations \cite{DengTian}. Here we use the boundary traces
to obtain sharp angular coercivity. We then prove invertibility of
the full Dirichlet linearization and use the multiplier as parameter.
Restriction to the energy sphere may leave a one-dimensional kernel.
Higher stability powers also occur for the Caffarelli--Kohn--Nirenberg
inequality \cite{FP} and for curvature functionals \cite{ENS,AKRW}.

For $0\ne v\in H$ put
\[
 A(\beta,v)=\partial_\beta J_\beta(v)=\int_B v^2e^{\beta v^2}\,dx,
 \qquad A_v=A(\beta,v),\qquad \mu_v=A_v^{-1}.
\]
At a stationary point on $\|v\|_H=1$ set
$V_v=\mu_ve^{\beta v^2}(1+2\beta v^2)$.
Then
\[
 Pv=\mu_vve^{\beta v^2},\qquad L_v=P-V_v,\qquad
 T_v=\{h\in H:\langle h,v\rangle_H=0\}.
\]
On $T_v$ the Hessian of the deficit is $2\beta A_v q_v$, where
\[
 q_v(h,k)=\langle h,k\rangle_H-\int_B V_vhk\,dx .
\]
We call $(\beta,v)$ degenerate if $q_v|_{T_v}$ has a nonzero kernel.

\begin{theorem}[Extremals and exceptional exponents]\label{mainfour}\label{mainexceptional}
For each $0<\beta\le\beta_m$, the set $\mathcal M_\beta$ is finite.
At each $v\in\mathcal M_\beta$, $L_v:H\to H^*$ is invertible and
$\dim\ker(q_v|_{T_v})\le1$. For fixed $m$ only finitely many
extremal pairs $(\beta,v)$ with $0<\beta\le\beta_m$ are degenerate.
\end{theorem}

\begin{theorem}[Optimal powers and the constrained spectral gap]\label{mainstability}\label{uniformpower}
For $0<\beta\le\beta_m$ each $v\in\mathcal M_\beta$ has a least local
power $p_v$ in $\delta_\beta\ge c_v d_\beta^{p_v}$ on $X$ near $v$.
At a nondegenerate pair $p_v=2$. At a degenerate extremal pair $(\beta_0,v_0)$,
set $\mu_0=\mu_{v_0}$ and let $z(\mu)$ be the local analytic branch
\[
 Pz=\mu ze^{z^2},\qquad z(\mu_0)=\sqrt{\beta_0}\,v_0,\qquad
 E(\mu)=\|z(\mu)\|_H^2 .
\]
There are an odd integer $k\ge3$ and $a<0$ such that
\[
 E(\mu_0+t)=\beta_0+at^k+O(|t|^{k+1}),\qquad p_{v_0}=k+1 .
\]
Write $u(\mu)=z(\mu)/\sqrt{E(\mu)}$, $c=\|u'(\mu_0)\|_H>0$ and
$v_\beta=u(\mu(\beta))$, where $E(\mu(\beta))=\beta$. Then
\[
 \inf_{\substack{h\perp_H v_\beta\\\|h\|_H=1}}q_{v_\beta}(h,h)
 \sim \frac{k(-a)^{1/k}}{2\beta_0\mu_0c^2}
          |\beta-\beta_0|^{(k-1)/k}
 \qquad(\beta\to\beta_0,\ \beta\ne\beta_0).
\]
At $\beta_0=\beta_m$ the limit is from the left. The form here is
evaluated at the normalized stationary solution.

For each $0<\beta\le\beta_m$ there is $c_\beta>0$ such that
\[
 \delta_\beta(u)\ge c_\beta d_\beta(u)^{p_\beta}
 \quad (u\in X),\qquad p_\beta=\max_{v\in\mathcal M_\beta}p_v .
\]
No smaller power works, even for radial $u$. The powers have a common
finite upper bound for fixed $m$. One has $p_\beta=2$ exactly when all
extremals at $\beta$ are nondegenerate.
\end{theorem}

Invertibility of $L_v$ leaves one possible null direction on $T_v$.
It is generated by $L_v^{-1}Pv$ when $\langle Pv,L_v^{-1}Pv\rangle=0$.
The finite exceptional set may be empty. The spectral asymptotic
requires only stationarity along the nearby branch.

\begin{remark}
For radial $g$ the identity
\[
 P_n(x_i g)=x_iP_{n+2}g,\qquad P_d=(-\Delta_d)^m,
\]
transfers the entire first angular sector to radial functions in
dimension $n+2$. Differentiating $v$ gives the comparison function
$-v'/r$. Its boundary trace determines the sharp constant in
Theorem \ref{mainangular}.
Let $v$ be a positive extremal and $h\in\ker L_v$.
The constrained second variation gives $h\in T_v$, so angular
coercivity implies that $h$ is radial. Applying the boundary pairing
of Lemma~\ref{greenpair} to $rv'$ and $h$ gives $v^{(m)}(1)h^{(m)}(1)=0$.
Since $v^{(m)}(1)\ne0$ by Lemma~\ref{boggio},
Lemma~\ref{threetrace} rules out a nonzero radial solution $h$.
For the constrained kernel the equation is $L_vh=cPv$.
Proposition \ref{fourinverse} treats this equation separately.
\end{remark}

Sections \ref{secangular}--\ref{seccompact} give the local powers
and their global counterparts. At $\beta_m$ the compactness step
uses only the strict gap proved in Sections \ref{secendpoint}
and \ref{secdomains}. The proof of the gap on the ball uses
Proposition \ref{sign} for polynomial functionals.
Section \ref{secdomains} then compares the excess at a common pole
in three nested domains.

\section{Angular coercivity and local stability}\label{secangular}
\subsection{Sharp coercivity in the angular sectors}
Let $P_d=(-\Delta_d)^m$ on $B^d$ with zero traces of orders $0,\ldots,m-1$.
In $H=H_0^m(B^n)$ let $H_{\mathrm{rad}}$ denote the radial subspace.
Its orthogonal complement $H_{\mathrm{ang}}$ consists of functions
with zero spherical mean. The first angular mode in $B^n$ corresponds
to a radial problem in $B^{n+2}$.

\begin{theorem}[Sharp nonradial coercivity]\label{mainangular}
Let $n\geq2m$. Suppose $v\in C^\infty(\overline{B^n})\cap H_0^m(B^n)$ solves
\[
 (-\Delta)^mv=f(|x|,v),\qquad v>0\quad\text{in }B^n .
\]
Put $M=\max v$. Assume $(x,s)\mapsto f(|x|,s)$ is smooth near $\overline{B^n}\times[0,M]$ and
\[
 \begin{gathered}
 f(r,s)\geq0,\quad f_r(r,s)\leq0
       \qquad(0<r\leq1,\ 0\leq s\leq M),\\
 f_s(r,s)>0\quad(0\leq r\leq1,\ 0<s\leq M),
 \qquad f_s(r,0)\geq0.
 \end{gathered}
\]
Then $v$ is radial and strictly decreasing. Set $V(r)=f_s(r,v(r))$, and let $\Lambda_1$ be the first eigenvalue of
\[
 (-\Delta_{n+2})^m\phi=\Lambda V\phi\quad\text{in }B^{n+2}
\]
with homogeneous Dirichlet traces, where $V$ is transferred radially. Then $\Lambda_1>1$ and
\begin{equation}\label{angularcoercivity}
 \|h\|_H^2-\int_{B^n}Vh^2
 \geq(1-\Lambda_1^{-1})\|h\|_H^2
 \qquad(h\in H_{\mathrm{ang}}).
\end{equation}
The coefficient is optimal. If $\phi_1(r)>0$ is a first eigenfunction on $B^{n+2}$, equality holds precisely for
\[
 h(x)=(b\cdot x)\phi_1(|x|),\qquad b\in\mathbb R^n .
\]
\end{theorem}

\begin{lemma}[Positivity and the first nonzero boundary trace]\label{boggio}
Suppose $W\in C^\infty(\overline{B^d})$, $W\ge0$ and $W>0$ in $B^d$.
The first weighted eigenvalue of $P_d\phi=\lambda W\phi$ is positive and simple. Its eigenfunction can be chosen strictly positive and is radial if $W$ is radial.
If $u$ is radial, $P_du=g\ge0$, $g\not\equiv0$, and $u\in C^\infty(\overline{B^d})\cap H_0^m(B^d)$, then
\[
 u>0\quad\text{in }B^d,\qquad (-1)^m u^{(m)}(1)>0 .
\]
\end{lemma}
\begin{proof}
By Boggio's formula \cite{Boggio,GS}, the compact self-adjoint operator
$K=W^{1/2}P_d^{-1}W^{1/2}$ on $L^2(B^d)$ has strictly positive kernel. For sign-changing $\psi$,
\[
 \langle K|\psi|,|\psi|\rangle-\langle K\psi,\psi\rangle
 =4\langle K\psi^+,\psi^-\rangle>0 .
\]
Each top eigenfunction has one sign and, by the integral equation,
is strictly positive up to sign. Orthogonality gives simplicity.
The maps $\psi\mapsto P_d^{-1}W^{1/2}\psi$ and
$\phi\mapsto W^{1/2}\phi$ identify the two eigenvalue problems
with reciprocal eigenvalues. Elliptic regularity gives smoothness
of $\phi$. For radial $W$, rotations preserve the positive normalized
eigenfunction.

For $\theta\in\partial B^d$, the Dirichlet Green function satisfies
\[
 \lim_{x\to\theta}\frac{G(x,y)}{(1-|x|^2)^m}
 =c_{m,d}\frac{(1-|y|^2)^m}{|\theta-y|^d}>0
\]
locally uniformly in $y\in B^d$. Integration on a compact set of positive $g$-mass gives $u(r)\ge c(1-r)^m$ near $1$. The zero traces and Taylor's formula give $(-1)^mu^{(m)}(1)>0$.
\end{proof}

\begin{lemma}[Boundary pairing]\label{greenpair}
Let $h,\phi\in C^\infty(\overline{B^d})$ be radial with
$h^{(j)}(1)=0$ for $0\le j<m-1$ and $\phi^{(j)}(1)=0$ for $0\le j<m$. Then
\[
 \int_0^1(hP_d\phi-\phi P_dh)r^{d-1}\,dr
 =-h^{(m-1)}(1)\phi^{(m)}(1).
\]
\end{lemma}
\begin{proof}
Apply Green's identity on the full ball and divide by $|S^{d-1}|$. The boundary products of highest order sum to
\[
 (-1)^m\sum_{j=0}^{2m-1}(-1)^j h^{(j)}(1)\phi^{(2m-1-j)}(1)
 =-h^{(m-1)}(1)\phi^{(m)}(1).
\]
All other boundary products have total order at most $2m-2$. A nonzero product would require order at least $m-1$ on $h$ and at least $m$ on $\phi$.
\end{proof}

For $n\ge2m$ put $\alpha=(n-2m)/2$ and $t=-\log r$. Given a real spherical harmonic $Y_\ell$ of degree $\ell\ge1$ with $\int_{S^{n-1}}Y_\ell^2=1$, write
\[
 u(r,\theta)=r^{-\alpha}F(t)Y_\ell(\theta),\qquad E_{m,\ell}(F)=\|u\|_{H_0^m(B^n)}^2 .
\]
The cylinder factorizations in \cite{CM,AKRW} take the following form on each Dirichlet sector.

\begin{lemma}[Angular energy]\label{factor}
The space of profiles is $\mathcal X=H_0^m(0,\infty)$ for every $\ell\ge1$. If
\[
 p_{m,n,\ell}(x)=\prod_{j=0}^{m-1}\bigl(x+(\ell+\alpha+2j)^2\bigr)
               =\sum_{k=0}^m c_{m,n,\ell,k}x^k ,
\]
then
\begin{equation}\label{energyfactor}
 E_{m,\ell}(F)=\sum_{k=0}^m c_{m,n,\ell,k}\int_0^\infty|F^{(k)}|^2\,dt .
\end{equation}
In particular $E_{m,\ell}(F)-E_{m,1}(F)\ge[p_{m,n,\ell}(0)-p_{m,n,1}(0)]\|F\|_2^2$, with a strictly positive bracket for $\ell\ge2$.
\end{lemma}
\begin{proof}
Set $D=\partial_t$, $a_j=\alpha+2j$. For $F\in C_c^\infty(0,\infty)$,
\[
 \Delta_n(r^{-a_j}F Y_\ell)=r^{-a_j-2}Y_\ell
       (D+a_j+\ell)(D+a_j-\ell-n+2)F .
\]
Since $n-2=2\alpha+2m-2$, the factors for $0\le j<m$ pair into opposite roots. In the energy integral the radial measure becomes $r^{n-1-2\alpha-2m}dr=-dt$. Hence
\[
 E_{m,\ell}(F)=\int_0^\infty F\,p_{m,n,\ell}(-D^2)F\,dt .
\]
Integration by parts proves \eqref{energyfactor}. All coefficients are positive, so the norm is equivalent to $\|F\|_{H^m(0,\infty)}$. Annular profiles thus complete to $\mathcal X$.

Let $\Pi u=a(r)Y_\ell$ denote the projection onto a fixed harmonic.
For $u\in C_c^\infty(B^n)$ each homogeneous Taylor term of degree $j$
projects to zero unless $j=\ell+2i$ with $i\ge0$. In that case the
projection is a multiple of $r^{2i}r^\ell Y_\ell$, a polynomial.
The Taylor remainder estimates thus give smoothness at the origin.
Since $\Pi$ commutes with $P_n$,
\[
 \langle \Pi u,u-\Pi u\rangle_H
 =\int_{B^n}\Pi(P_nu)(u-\Pi u)=0,\qquad \|\Pi u\|_H\le\|u\|_H .
\]
The same expansion gives $(r\partial_r)^j a=O(r^\ell)$ at zero for
$0\le j\le m$. Hence $F=r^\alpha a$ and its derivatives through
order $m$ are $O(e^{-(\alpha+\ell)t})$ as $t\to\infty$.
Cutting off at large $t$ gives convergence in $H^m$.
Density identifies the whole sector with $\mathcal X$.
All coefficients of $p_{m,n,\ell}$ are nondecreasing in $\ell$, and the constant coefficient increases strictly. This gives the last estimate in the lemma.
\end{proof}

\begin{proof}[Proof of Theorem \ref{mainangular}]
For the symmetry argument use $f_*(r,s)=f(r,\min\{s,M\})$, $s\ge0$.
This function is nonnegative, nonincreasing in $r$, and
nondecreasing and uniformly Lipschitz in $s$.
By \cite[Theorem 1 and Remark 1(v)]{BGW}, $v$ is radial and strictly
decreasing. In the linearized equation we use the original smooth $f$.
For $0\le r<1$,
\[
 f(r,v(r))=f(r,0)+\int_0^{v(r)}f_s(r,s)\,ds>0,\qquad V(r)>0.
\]

Put $N=n+2$. The polar Laplacian gives
\[
 \Delta_n(rgY_1)=rY_1\bigl(g''+(N-1)g'/r\bigr).
\]
Iteration and integration by parts give, first for smooth radial $g$ with zero Dirichlet traces,
\begin{equation}\label{raiseenergy}
 \begin{aligned}
 \|rgY_1\|_{H_0^m(B^n)}^2&=\int_0^1gP_Ng\,r^{N-1}\,dr
       =|S^{N-1}|^{-1}\|g\|_{H_0^m(B^N)}^2,\\
 \int_{B^n}V(rgY_1)^2&=|S^{N-1}|^{-1}\int_{B^N}Vg^2.
 \end{aligned}
\end{equation}
Multiplication by $r$ preserves the zero traces at $1$.
Rotational averaging gives density of the smooth radial functions.
The resulting map has closed range by \eqref{raiseenergy}.
Its range contains the annular profiles, hence the entire $Y_1$
sector by Lemma \ref{factor}.

Take the positive first eigenfunction $\phi_1$ on $B^N$ and put $h=-v'/r$.
Near zero write $v=b(r^2)$ and $f=a(r^2,s)$.
Thus $h=-2b'(r^2)$ and $f_r(r,v)/r=2\partial_1a(r^2,v)$
extend smoothly to the origin. The same holds for $V$.
Differentiate the equation in $x_i$. Since $\partial_i v=-x_i h$,
\[
 P_Nh=Vh-r^{-1}f_r(r,v),\qquad
 h^{(j)}(1)=0\ (0\le j<m-1),\quad h^{(m-1)}(1)=-v^{(m)}(1).
\]
Lemma \ref{greenpair} yields
\[
 (\Lambda_1-1)\int_0^1 Vh\phi_1\,r^{N-1}\,dr
 =v^{(m)}(1)\phi_1^{(m)}(1)-\int_0^1 f_r(r,v)\phi_1\,r^{N-2}\,dr>0 .
\]
Indeed $f_r\le0$, and the boundary product is positive by Lemma \ref{boggio} applied to $v$ and $\phi_1$. Also $h\ge0$ and $h\not\equiv0$. Thus $\Lambda_1>1$.

The weight in Lemma \ref{factor} is the same for every $\ell$. Indeed,
\[
 \int_{B^n}Vu^2=\int_0^\infty UF^2\,dt,\qquad U(t)=e^{-2mt}V(e^{-t}).
\]
By \eqref{raiseenergy}, $E_{m,1}(F)\ge\Lambda_1\int UF^2$.
Equality holds precisely when $u$ is a multiple of $r\phi_1 Y_1$.
For $\ell\ge2$, set $d=[p_{m,n,2}(0)-p_{m,n,1}(0)]/\|U\|_\infty>0$.
Then
\[
 E_{m,\ell}(F)\ge E_{m,1}(F)+d\|U\|_\infty\|F\|_2^2
       \ge(\Lambda_1+d)\int_0^\infty UF^2\,dt .
\]
Take a real orthonormal basis of spherical harmonics. The corresponding
projections in Lemma \ref{factor} are mutually orthogonal in $H$.
If $h\in H_{\mathrm{ang}}$ is orthogonal to all their ranges, then
each projection of $h$ vanishes in $H$, hence also in $L^2(B^n)$.
Completeness on almost every sphere gives $h=0$.
Summation gives \eqref{angularcoercivity}, since convergence in $H$
implies convergence in $L^2(V\,dx)$. The strict gap for $\ell\ge2$
and simplicity of $\Lambda_1$ give exactly the equality cases stated
in the theorem.
\end{proof}

The operator $I-P_n^{-1}V$ preserves both subspaces. By \eqref{angularcoercivity}, every eigenvector with nonpositive eigenvalue is radial.

\subsection{The constrained Hessian and local reduction}\label{secanalytic}\label{seclocal}

For the rest of this section let $\Omega\subset\mathbb R^{2m}$
be smooth and bounded. Write $H=H_0^m(\Omega)$ and let $X$ be
its closed unit ball. Use the notation of Section \ref{secintro}
for $\Omega$. In $A_v$ and $q_v$ the integrals are now over $\Omega$.

\begin{lemma}[Local analyticity]\label{analytic}
The map $(\beta,u)\mapsto J_\beta(u)$ is real analytic on
$(0,\infty)\times H$. For each $\beta>0$, $v\in H$ and $q>0$
there exists $\rho>0$ such that
\[
 \sup_{\|h\|_H\leq\rho}\int_\Omega e^{q\beta(v+h)^2}<\infty.
\]
\end{lemma}
\begin{proof}
Choose $b\in C_c^\infty(\Omega)$ and $\rho>0$ such that
$2q\beta(\|v-b\|_H+\rho)^2<\beta_m$. For $\|h\|_H\leq\rho$,
\[
 \int_\Omega e^{q\beta(v+h)^2}
 \leq e^{2q\beta\|b\|_\infty^2}
       \int_\Omega e^{2q\beta(v-b+h)^2}\leq C
\]
by Adams' inequality. Taking $h=0$ gives $e^{av^2}\in L^1(\Omega)$ for every $a>0$.

For $k\geq0$, set
\[
 P_k(h)=\sum_{i+2j=k}\frac{(2\beta)^i\beta^j}{i!j!}
            \int_\Omega e^{\beta v^2}v^i h^k .
\]
Each $P_k$ is a continuous homogeneous polynomial. Indeed,
$e^{\beta v^2}v^i\in L^2(\Omega)$ and $H\hookrightarrow L^{2k}(\Omega)$ for $k\geq1$.
Take $4\beta\rho^2<\beta_m$. For $\|h\|_H\leq\rho$,
\[
 \sum_{i,j\geq0}\frac{(2\beta)^i\beta^j}{i!j!}
    \int_\Omega e^{\beta v^2}|v|^i |h|^{i+2j}
 =\int_\Omega e^{\beta(|v|+|h|)^2}
 \leq \|e^{2\beta v^2}\|_2\|e^{2\beta h^2}\|_2\leq C_v.
\]
Thus $J_\beta(v+h)=\sum_{k\geq0}P_k(h)$. Homogeneity gives
$|P_k(h)|\leq C_v(\|h\|_H/\rho)^k$. The series converges uniformly on each smaller ball.
Joint analyticity follows from $J_\beta(u)=J_1(\sqrt\beta\,u)$.
\end{proof}

For $\beta>0$ and $u\in H$ define
\[
 N_\beta(u)=u e^{\beta u^2}=\frac{J_\beta'(u)}{2\beta}\in H^*,\qquad
 A(\beta,u)=\int_\Omega u^2e^{\beta u^2}\,dx=\partial_\beta J_\beta(u).
\]
Lemma \ref{analytic} justifies differentiation under the integral.
Both maps are analytic. For $u\ne0$, $A(\beta,u)>0$.
At a unit stationary point $v$, $A(\beta,v)=A_v$.

Fix $0<\beta\le\beta_m$ and $v\in\mathcal M_\beta$.
The multiplier rule gives $Pv=\mu_vve^{\beta v^2}$.
By Lemma \ref{analytic} the right-hand side belongs to
$L^p(\Omega)$ for all $1<p<\infty$. Dirichlet regularity and
bootstrapping give $v\in C^\infty(\overline\Omega)$
\cite[Appendix A]{DM}.

For $h\in T_v$, put
\[
 \Psi_v(h)=\frac{v+h}{(1+\|h\|_H^2)^{1/2}},\qquad
 F_v(h)=\delta_\beta(\Psi_v(h)).
\]
On $T_v$ we have $D\Psi_v(0)=I$ and
$D^2\Psi_v(0)[h,k]=-\langle h,k\rangle_Hv$. Hence
\begin{equation}\label{hessian}
 \begin{aligned}
 D^2F_v(0)[h,k]
 &=J_\beta'(v)[v]\langle h,k\rangle_H-J_\beta''(v)[h,k]\\
 &=2\beta A_vq_v(h,k),\qquad h,k\in T_v .
 \end{aligned}
\end{equation}
Formula \eqref{hessian} holds at every stationary point of unit norm.
At an extremal, minimality of $F_v(0)$ gives $q_v(h,h)\geq0$ on $T_v$.

\begin{lemma}[Fredholm structure and index]\label{fredholm}
At an extremal the energy realization of $q_v$ is a compact
self-adjoint perturbation of the identity with Morse index one.
Its compression to $T_v$ is nonnegative, has finite-dimensional
kernel and is coercive on the orthogonal complement of this
kernel in $T_v$.
\end{lemma}
\begin{proof}
Let $i:H\to L^2(\Omega)$ be the compact embedding. Since $V_v$ is bounded and real,
\[
 Q=I-i^*V_vi,\qquad Q_T=\Pi_{T_v}Q|_{T_v}
            =I_{T_v}-\Pi_{T_v}i^*V_vi|_{T_v}
\]
are self-adjoint compact perturbations of the identity. By \eqref{hessian}, $Q_T\geq0$. The spectral theorem gives a gap above its finite-dimensional kernel. Every two-dimensional subspace meets $T_v$ in a nonzero vector, whereas
\[
 q_v(v,v)=1-\mu_vA_v-2\beta\mu_v\int_\Omega v^4e^{\beta v^2}
         =-2\beta\mu_v\int_\Omega v^4e^{\beta v^2}<0 .
\]
Thus $Q$ has index one.
\end{proof}

\begin{proposition}[Sign and symmetry of maximizers]\label{sign}\label{adamsangular}
Let $B\subset\mathbb R^{2m}$ be the unit ball. Assume that $\Phi\in C^\infty([0,\infty))$ satisfies
\[
 \Phi'(t)>0,\qquad \Phi''(t)\geq0\qquad(t\geq0).
\]
Suppose $v\in C^\infty(\overline B)\cap H_0^m(B)$, $\|v\|_H=1$, locally maximizes $\int_B\Phi(v^2)$ along smooth variations on the energy sphere. Then, up to sign, $v$ is positive, radial and strictly decreasing in $|x|$.

In particular every Adams extremal has these properties. At each such extremal $q_v$ is coercive on $H_{\mathrm{ang}}$, and every constrained kernel vector is radial. Coercivity on $T_v$ is equivalent to coercivity on $T_v\cap H_{\mathrm{rad}}$.
\end{proposition}
\begin{proof}
For smooth $h\in H$ put $y_t=(v+th)/\|v+th\|_H$. With
$W=\Phi'(v^2)$ and $\mu=(\int_B Wv^2)^{-1}$, stationarity gives
\[
 0=\tfrac12\left.\frac d{dt}\right|_{t=0}\int_B\Phi(y_t^2)
   =\int_B Wvh-\mu^{-1}\langle v,h\rangle_H .
\]
Thus $Pv=\mu Wv$. For $h\perp_Hv$, $y'_0=h$ and $y''_0=-\|h\|_H^2v$.
The second variation gives
\[
 Q(h):=-\frac{\mu}{2}\left.\frac{d^2}{dt^2}\right|_{t=0}\int_B\Phi(y_t^2)
 =\|h\|_H^2-\mu\int_B\bigl(W+2v^2\Phi''(v^2)\bigr)h^2\ge0.
\]
Suppose $v$ changes sign. The smooth positive first eigenfunction
$P\phi=\lambda_1W\phi$ has $\lambda_1<\mu$ by Lemma \ref{boggio}.
Weighted orthogonality gives $\langle v,\phi\rangle_H=\mu\int_B Wv\phi=0$.
Hence
\[
 0\le Q(\phi)
 =(\lambda_1-\mu)\int_B W\phi^2-2\mu\int_B v^2\Phi''(v^2)\phi^2<0 ,
\]
a contradiction.
Choose the sign so that $v\ge0$. Boggio's kernel gives $v>0$. Since
$f(s)=\mu s\Phi'(s^2)$ satisfies $f(0)=0$ and
$f'(s)=\mu(\Phi'(s^2)+2s^2\Phi''(s^2))>0$,
Theorem \ref{mainangular} gives radial symmetry and strict decrease.
Lemma \ref{boggio} then gives $(-1)^mv^{(m)}(1)>0$.

For $\Phi(t)=e^{\beta t}$, one has $Q(h)=q_v(h,h)$ and $f'(v)=V_v$. Thus $q_v$ is coercive on $H_{\mathrm{ang}}$. Both the energy and potential pairings are orthogonal on
\[
 T_v=(T_v\cap H_{\mathrm{rad}})\oplus H_{\mathrm{ang}} .
\]
For a constrained kernel vector $h$, testing against its angular component $h_1$ gives $q_v(h_1,h_1)=0$, whence $h_1=0$. The same decomposition gives the criterion for coercivity.
\end{proof}

For general $\Omega$ put $K_v=\ker Q_T$ and $R_v=K_v^\perp\cap T_v$.
We use the finite-dimensional reduction of \cite{ENS,Feehan}.

\begin{theorem}[Local finite-power estimate and quadratic criterion]\label{local}
For each $v\in\mathcal M_\beta$, there exist $p\geq2$ and $c_v>0$ such that
\[
 \delta_\beta(u)\geq c_v d_\beta(u)^p
\]
near $v$ in the closed energy unit ball. One may take $p=2$ if and only if the local extremal set is an analytic submanifold tangent to $K_v$ at $v$. On a ball all extremals and all vectors in $K_v$ are radial. If $K_v=\{0\}$, then $v$ is isolated and one may take $p=2$.
\end{theorem}
\begin{proof}
Write $F=F_v$ and $G(k,r)=\Pi_{R_v}\nabla F(k+r)$ for $(k,r)\in K_v\times R_v$.
By \eqref{hessian},
\[
 D_rG(0,0)=2\beta A_v Q_T|_{R_v},\qquad D_kG(0,0)=0 .
\]
Lemma \ref{fredholm} gives invertibility on $R_v$. The analytic implicit-function theorem yields a local graph $w:K_v\to R_v$ with $G(k,w(k))=0$ and $w(0)=Dw(0)=0$.
Put $f(k)=F(k+w(k))$. We have $f\geq0$ and $f(0)=Df(0)=D^2f(0)=0$.
For $z\in R_v$, Taylor's formula gives
\[
 F(k+w(k)+z)-f(k)
 =\int_0^1 (1-s)D^2F(k+w(k)+sz)[z,z]\,ds .
\]
Coercivity at zero and continuity of $D^2F$ imply, in a neighborhood of $(0,0)$,
\begin{equation}\label{splitting}
 f(k)+c\|z\|_H^2\leq F(k+w(k)+z)\leq f(k)+C\|z\|_H^2 .
\end{equation}

In the chart $u=\Psi_v(k+w(k)+z)$ the extremals correspond to $Z\times\{0\}$, where $Z=f^{-1}(0)$. The inverse is given by
\[
 h=\frac{u}{\langle u,v\rangle_H}-v,\qquad
 k=\Pi_{K_v}h,\qquad z=\Pi_{R_v}h-w(k).
\]
Both maps have bounded derivatives after shrinking the neighborhoods.
Choose $r>0$ so that the image contains the spherical neighborhood of
radius $3r$ about $v$. For $\|u-v\|_H<r$, an extremal outside the
chart is at distance at least $2r$, whereas $d_\beta(u)<r$.
The two Lipschitz bounds therefore give
\[
 d_\beta(u)\asymp\inf_{a\in Z}(\|k-a\|_H+\|z\|_H)
 =\operatorname{dist}(k,Z)+\|z\|_H .
\]
If $f$ vanishes identically near zero, take $p=2$. Otherwise the
analytic distance inequality on $K_v$ gives
$f(k)\geq c\operatorname{dist}(k,Z)^p$ near zero for some $p\geq2$,
after increasing $p$ if needed
\cite[Corollary 4 and Remark 1.4]{FeehanDistance}.
By \eqref{splitting}, for $\|z\|_H\leq1$,
\[
 F(k+w(k)+z)\geq c'\bigl(\operatorname{dist}(k,Z)^p+\|z\|_H^p\bigr)
 \geq c''d_\beta(u)^p .
\]

If the estimate is quadratic, then at $z=0$,
$f(k)\geq c_0\operatorname{dist}(k,Z)^2$.
Take $r>0$ with $\sup_{B_r}\|D^2f\|<c_0$.
For $|k|<r/4$ choose $a\in Z\cap\overline B_r$ minimizing $|k-a|$.
Since $0\in Z$, $|k-a|\le|k|$ and $|a|\le2|k|<r/2$.
Thus $|k-a|=\operatorname{dist}(k,Z)$.
By nonnegativity, $f(a)=Df(a)=0$. Taylor's formula gives
\[
 c_0|k-a|^2\le f(k)\le\tfrac12 c_0|k-a|^2 .
\]
Hence $f=0$ near zero. In this case \eqref{splitting} gives quadratic
growth. The extremal set is the image under $\Psi_v$ of the graph of
$w$, with tangent space $K_v$ at $v$. Conversely, on any such extremal
manifold the derivative of $u\mapsto\Pi_{K_v}\Psi_v^{-1}(u)$ at $v$
is $I_{K_v}$. Its image contains a neighborhood of zero in $K_v$.
Thus $f=0$ there. For $K_v=\{0\}$ the graph consists of one point.
On a ball the radial assertions follow from Proposition \ref{sign}.

For $u=ry$ near $v$, $\|y\|_H=1$ and $0<r\leq1$, we have
\[
 J_\beta(y)-J_\beta(ry)
 \geq\beta(1-r^2)\|y\|_2^2
 \geq\tfrac14\beta\|v\|_2^2(1-r).
\]
Since $p\ge2$ and $d_\beta(ry)\le d_\beta(y)+1-r$,
\[
 \delta_\beta(ry)\ge c\bigl(d_\beta(y)^p+(1-r)^p\bigr)
 \ge 2^{1-p}c\,d_\beta(ry)^p .
\]
Under the manifold condition, any unit $z\in R_v$ gives
$\delta_\beta(\Psi_v(tz))\asymp t^2$ and $d_\beta(\Psi_v(tz))\asymp |t|$. Thus the quadratic power is optimal.
\end{proof}

\subsection{Compactness at fixed and varying exponents}
\begin{lemma}[Nonvanishing compactness]\label{nonvanishing}
Let $\|u_j\|_H\leq1$, $0<\beta\leq\beta_m$ and $J_\beta(u_j)\to S_\beta$.
If $u_j\rightharpoonup v\ne0$, then $v\in\mathcal M_\beta$ and $u_j\to v$ in $H$.
Such a strongly convergent subsequence exists whenever $\beta<\beta_m$
or $\inf_j\|u_j\|_2>0$.
\end{lemma}
\begin{proof}
If $u_j\rightharpoonup v\ne0$, then
$\limsup_j\|u_j-v\|_H^2\le1-\|v\|_H^2$. Choose $p,q>1$ and
$\varepsilon>0$ with $pq(1+\varepsilon)(1-\|v\|_H^2)<1$.
Using $u_j^2\le(1+\varepsilon)(u_j-v)^2+(1+\varepsilon^{-1})v^2$
and H\"older's inequality with exponents $p$ and $p/(p-1)$, we get
\[
 \sup_j\int_\Omega e^{q\beta_m u_j^2}<\infty
\]
by Adams' inequality and Lemma \ref{analytic}.
This is the nonzero-limit estimate of \cite[Proposition 3.1]{DM}
and \cite{Nguyen}. Compact embedding gives $u_j\to v$ in $L^2$.
Vitali's theorem gives $J_\beta(v)=S_\beta$. Thus $\|v\|_H=1$ and
$\limsup_j\|u_j-v\|_H^2\leq1-\|v\|_H^2=0$.

If $\inf_j\|u_j\|_2>0$, compactness in $L^2$ excludes a zero weak limit.
If $\beta<\beta_m$, take $1<q<\beta_m/\beta$. Adams' inequality gives
$\sup_j\int_\Omega e^{q\beta u_j^2}<\infty$. A zero weak limit would
force $S_\beta=|\Omega|$, whereas $J_\beta(u)>|\Omega|$ for $0\ne u\in X$.
\end{proof}

\begin{lemma}[Subcritical parameters]\label{parametercompact}
Let $I=[b_0,b_1]\subset(0,\beta_m)$. The maps $\beta\mapsto J_\beta(u)$ are uniformly Lipschitz on $I$ for $u\in X$.
If $\beta_j\to\beta$ in $I$ and $\delta_{\beta_j}(u_j)\to0$ for $u_j\in X$,
a subsequence converges strongly in $H$ to an element of $\mathcal M_\beta$.
In particular, the set
\[
 \mathcal K_I=\{(\beta,v):\beta\in I,\ v\in\mathcal M_\beta\}
\]
is compact in $I\times H$. The multiplier is continuous and bounded above and below by positive constants on $\mathcal K_I$.
\end{lemma}
\begin{proof}
For $b_1<b_2<\beta_m$ and $t\ge0$,
$te^{\beta t}\le[e(b_2-b_1)]^{-1}e^{b_2t}$. Adams' inequality bounds $\partial_\beta J_\beta(u)$ uniformly. The same Lipschitz bound holds for $S_\beta$.
Thus, for $\beta_j\to\beta$ in $I$,
\[
 0\le\delta_\beta(u_j)\le\delta_{\beta_j}(u_j)+2C|\beta_j-\beta|.
\]
Lemma \ref{nonvanishing} gives the claimed convergence.
Apply this to exact maximizers to obtain compactness of $\mathcal K_I$.
By Lemma \ref{analytic},
$A_v=\partial_\beta J_\beta(v)>0$ is continuous on $\mathcal K_I$.
The bounds follow from $\mu_v=A_v^{-1}$.
\end{proof}

\begin{lemma}[Compactness up to the critical exponent]
\label{endpointcompactall}\label{subcriticalendpointcompact}
Assume $S_{\beta_m}>C_0(\Omega)$. Let $0<\beta_j\leq\beta_m$, $\beta_j\to\beta_m$, and let $u_j\in X$ satisfy $\delta_{\beta_j}(u_j)\to0$. A subsequence converges strongly in $H$ to some $v\in\mathcal M_{\beta_m}$. For exact extremals $u_j\in\mathcal M_{\beta_j}$, the multipliers converge along this subsequence to $\mu_v$, and the sequence is uniformly bounded in $L^\infty(\Omega)$.
\end{lemma}
\begin{proof}
For each fixed $w\in X$, Lemma \ref{analytic} gives $J_{\beta_j}(w)\to J_{\beta_m}(w)$. Taking the supremum in
$J_{\beta_m}(w)\le\liminf_j S_{\beta_j}\le\limsup_j S_{\beta_j}\le S_{\beta_m}$
shows that $S_{\beta_j}\to S_{\beta_m}$. Hence
\[
 S_{\beta_m}\ge J_{\beta_m}(u_j)\ge J_{\beta_j}(u_j)
 =S_{\beta_j}-o(1)\longrightarrow S_{\beta_m}.
\]
The strict gap excludes zero as a weak limit. Lemma \ref{nonvanishing}
gives strong convergence along a subsequence. For exact extremals,
$\mu_{u_j}\to\mu_v$ along this subsequence by Lemma \ref{analytic}.
The Dirichlet estimate and Sobolev embedding give
\[
 \|u_j\|_\infty\le C\|u_j\|_{W^{2m,2}(\Omega)}
 \le C'\mu_{u_j}\|u_j e^{\beta_j u_j^2}\|_2.
\]
For $Q>2\beta_m$, $s^2e^{2\beta_j s^2}\le C_Q e^{Qs^2}$.
Lemma \ref{analytic} bounds the last norm along every strongly
convergent subsequence. A subsequence with $\|u_j\|_\infty\to\infty$
would admit such a further subsequence.
\end{proof}

Sections \ref{secendpoint} and \ref{secdomains} establish the strict
gap on balls and on general domains, respectively. The gap proofs
use neither Lemma \ref{endpointcompactall} nor the branch analysis below.

\section{Radial invertibility and the order of degeneracy}\label{secfour}
Let $B=B^{2m}$, $m\ge2$, and $H=H_0^m(B)$.
We use the multiplier as a local parameter for the stationary solutions.

\subsection{Radial invertibility and isolation}
Fix $v\in\mathcal M_\beta$ with $0<\beta\le\beta_m$.
Set $g=Pv$ and $L_v=P-V_v:H\to H^*$. The constrained kernel equation is
\begin{equation}\label{bordered}
 L_vh=cg,\qquad \langle h,v\rangle_H=0.
\end{equation}
By Proposition \ref{adamsangular}, $h$ is radial. We use
$\langle\cdot,\cdot\rangle$ for the $H^*$--$H$ pairing.
The following restricted-form criterion is due to Maddocks
\cite{Maddocks,MaddocksErr}.

\begin{proposition}[Equivalent nondegeneracy tests]\label{slope}
At an extremal on $B$, the following conditions are equivalent.
\begin{enumerate}
\item $q_v$ is coercive on $T_v$.
\item $q_v$ is coercive on $T_v\cap H_{\mathrm{rad}}$.
\item The only solution of \eqref{bordered} is $(h,c)=(0,0)$.
\item $L_v$ is invertible and $s_v=\langle g,L_v^{-1}g\rangle<0$.
\end{enumerate}
When $L_v$ is invertible, the local solution branch $Pv_\mu=\mu v_\mu e^{\beta v_\mu^2}$ satisfies
\begin{equation}\label{slopeformula}
 \left.\frac{d}{d\mu}\|v_\mu\|_H^2\right|_{\mu=\mu_v}
 =\frac{2s_v}{\mu_v}.
\end{equation}
\end{proposition}
\begin{proof}
Proposition \ref{adamsangular} gives the equivalence of (1) and (2).
The annihilator of $T_v$ is $\mathbb Rg$. Hence
\[
 \ker Q_T=\{h\in T_v:L_vh=cg\text{ for some }c\in\mathbb R\}.
\]
Lemma \ref{fredholm} now gives the equivalence of (1) and (3).

Assume (1). If $L_vk=0$, put $a=\langle k,v\rangle_H$. Then
\[
 k-av\in T_v,\qquad 0\le q_v(k-av,k-av)=a^2q_v(v,v)\le0 .
\]
Since $q_v(v,v)<0$, $a=0$. Coercivity gives $k=0$.
The Fredholm index is zero, so $L_v$ is invertible.
For $z=L_v^{-1}g$ and $s=\langle g,z\rangle$ we obtain
\[
 z-sv\in T_v,\qquad
 0\le q_v(z-sv,z-sv)=-s+s^2q_v(v,v).
\]
Hence $s\le0$. Equality would imply $z\in T_v$ and $q_v(z,z)=0$,
contrary to (1) since $L_vz=g\ne0$. This proves (4).
Conversely, (4) and \eqref{bordered} imply
$h=cL_v^{-1}g$ and $cs_v=0$, hence (3).

For invertible $L_v$, apply the analytic implicit function theorem at
$(\mu_v,v)$ with $\beta$ fixed. Differentiation gives
\[
 L_v\dot v_{\mu_v}=\mu_v^{-1}g,\qquad
 2\langle v,\dot v_{\mu_v}\rangle_H=2\mu_v^{-1}\langle g,L_v^{-1}g\rangle .
\]
This proves \eqref{slopeformula}.
\end{proof}

\begin{lemma}[A nonvanishing radial boundary trace]\label{threetrace}
Let $m\geq1$, $n\geq2$, and let $V>0$ be smooth and radial on $\overline{B^n}$. Every nonzero smooth radial solution of
\[
 (-\Delta_n)^mh=Vh,\qquad h^{(j)}(1)=0\quad(0\leq j<m)
\]
which is regular at the origin satisfies $h^{(m)}(1)\ne0$.
\end{lemma}
\begin{proof}
We use the sign count of Lazzo--Schmidt \cite{LazzoSchmidt}. Set
\[
 a_{2j+1}=\Delta_n^jh,\qquad
 a_{2j+2}=r^{n-1}(\Delta_n^jh)',\quad 0\leq j<m,
 \qquad a_{2m+1}=(-1)^mVh.
\]
On $(0,1)$ the successive derivatives satisfy
\[
 a_{2j+1}'=r^{1-n}a_{2j+2},\qquad
 a_{2j+2}'=r^{n-1}a_{2j+3}.
\]
Suppose that zeros of an $a_i$ accumulate at $r_0\in[0,1]$.
Iteration of Rolle's theorem yields zeros of $a_{2m+1}$,
hence of $h$, accumulating at $r_0$. If $r_0>0$,
$h^{(l)}(r_0)=0$ for $0\leq l<2m$. Cauchy uniqueness gives $h=0$.

If $r_0=0$, all derivatives of the smooth radial profile vanish at
zero. Set $H_j=\Delta_n^jh$ for $0\leq j<m$ and $H_m=(-1)^mVh$.
Integrating $(r^{n-1}H_j')'=r^{n-1}H_{j+1}$ twice, we obtain
\[
 H_j(r)=\int_0^r t^{1-n}\int_0^t s^{n-1}H_{j+1}(s)\,ds\,dt,
 \qquad 0\leq j<m.
\]
For $M(r)=\max_{j<m}\|H_j\|_{L^\infty(0,r)}$, this gives
$M(r)\leq r^2\max(1,\|V\|_\infty)M(r)/(2n)$.
Thus $h=0$ near zero and then on $[0,1]$. Each $a_i$ therefore
has finitely many zeros.

Let $\sigma_i$ count the sign changes of $a_i$ in $(0,1)$.
Let $b_i$ count the endpoints where $a_i$ vanishes.
Choose $\sigma_i+1$ ordered interior points with alternating signs.
Adjoin the $b_i$ zero endpoints. The successive difference quotients
alternate in sign. Since $a_{i+1}$ is a positive multiple of $a_i'$
on $(0,1)$, the mean value theorem gives
\[
 \sigma_{i+1}\ge \sigma_i+b_i-1\qquad(1\le i\le2m).
\]
Regularity at the origin gives $a_{2j+2}(0)=0$ for $0\le j<m$.
At $r=1$ the leading term in $a_i(1)$ is $h^{(i-1)}(1)$
with coefficient one. Thus $a_i(1)=0$ for $1\le i\le m$.
If $h^{(m)}(1)=0$, then $a_{m+1}(1)=0$ as well. Summing gives
\[
 \sigma_{2m+1}-\sigma_1\ge\sum_{i=1}^{2m}b_i-2m
 \ge m+(m+1)-2m=1 .
\]
But $a_{2m+1}=(-1)^mV a_1$ and $V>0$, so $\sigma_{2m+1}=\sigma_1$.
\end{proof}

\begin{proposition}[Unconstrained invertibility in every critical dimension]\label{fourinverse}
Let $m\geq2$. For every Adams extremal on $B\subset\mathbb R^{2m}$, $L_v:H\to H^*$ is invertible. The scalar $s_v$ in Proposition \ref{slope} is nonpositive.
The constrained kernel is trivial for $s_v<0$ and equals
$\mathbb R L_v^{-1}Pv$ for $s_v=0$.
\end{proposition}
\begin{proof}
Since $L_{-v}=L_v$ and $T_{-v}=T_v$, take $v>0$.
First let $h\in\ker L_v$ and set $a=\langle h,v\rangle_H$.
Since $h-av\in T_v$,
\[
 0\le q_v(h-av,h-av)=a^2q_v(v,v).
\]
Lemma \ref{fredholm} gives $q_v(v,v)<0$, so $h\in T_v$.
Now $q_v(h,\xi)=0$ for all $\xi\in T_v$.
Proposition \ref{adamsangular} gives radiality, and elliptic
regularity gives $h\in C^\infty(\overline B)$.

Set $w=rv'$. At an interior point, differentiate
$P[v(\lambda\,\cdot)]=\lambda^{2m}(Pv)(\lambda\,\cdot)$ at
$\lambda=1$. Since $(Pv)'=V_vv'$, this gives
\[
 L_vw=2mPv,\qquad
 w^{(j)}(1)=0\quad(0\leq j<m-1),\qquad
 w^{(m-1)}(1)=v^{(m)}(1).
\]
Apply Lemma \ref{greenpair} to $w$ and $h$. The potential terms cancel, and therefore
\[
 2m\int_0^1hPv\,r^{2m-1}\,dr
 =\int_0^1(hL_vw-wL_vh)r^{2m-1}\,dr
 =v^{(m)}(1)h^{(m)}(1).
\]
The left side is $2m\langle h,v\rangle_H/|S^{2m-1}|=0$.
Since $v^{(m)}(1)\ne0$ by Lemma \ref{boggio}, $h^{(m)}(1)=0$.
Apply Lemma \ref{threetrace} with $V=V_v>0$ to obtain $h=0$.
The Fredholm index of $L_v$ is zero, so $L_v$ is invertible.

For a constrained kernel vector the term $wL_vh=cwPv$ in the pairing
need not vanish. Instead put $z=L_v^{-1}Pv$. The calculation in
Proposition \ref{slope} gives
\[
 0\le q_v(z-s_vv,z-s_vv)=-s_v+s_v^2q_v(v,v),\qquad s_v\le0 .
\]
Equation \eqref{bordered} reduces to $h=cz$, $cs_v=0$.
\end{proof}

\begin{lemma}[Compact positive-multiplier levels]\label{multipliercompact}
On a smooth bounded $\Omega\subset\mathbb R^{2m}$, take $0<\beta\leq\beta_m$ and $a>0$. The set
\[
 \mathcal M_\beta(a)=\{v\in\mathcal M_\beta:\mu_v\geq a\}
\]
is compact in $H_0^m(\Omega)$. Every extremal satisfies
\begin{equation}\label{multiplierupper}
 0<\mu_v\leq\frac{\beta}{S_\beta-|\Omega|}.
\end{equation}
\end{lemma}
\begin{proof}
For $v\in\mathcal M_\beta(a)$, $A_v\leq a^{-1}$. If $R>0$ and
$E\subset\Omega$ is measurable, then
\[
 \int_E e^{\beta v^2}\leq e^{\beta R^2}|E|
       +R^{-2}\int_{\{|v|>R\}}v^2e^{\beta v^2}
 \leq e^{\beta R^2}|E|+(aR^2)^{-1}.
\]
This proves uniform integrability. For $v_j\in\mathcal M_\beta(a)$ extract $v_j\rightharpoonup v$ in $H$ with $v_j\to v$ a.e. Vitali's theorem gives $J_\beta(v)=S_\beta$, so $\|v\|_H=1$ and convergence is strong. Lemma \ref{analytic} gives $A_{v_j}\to A_v$, hence $\mu_v\ge a$. Finally $e^t-1\le te^t$ gives $S_\beta-|\Omega|\le\beta A_v$.
\end{proof}

\begin{theorem}[Isolation and finiteness in every critical dimension]\label{discrete}
Let $B=B^{2m}$ be the unit ball. For each $0<\beta\leq\beta_m$,
$\mathcal M_\beta$ is finite and each extremal is isolated in $H_0^m(B)$.
\end{theorem}
\begin{proof}
Let $C$ be the set of accumulation points of $\mathcal M_\beta$ in
$H$. Continuity of $J_\beta$ gives $C\subset\mathcal M_\beta$,
and $C$ is closed. Suppose that $C\ne\varnothing$. At each $v\in C$,
Theorem \ref{local} excludes $K_v=\{0\}$, and Proposition
\ref{fourinverse} gives $\dim K_v=1$. Take a unit generator $\eta$.
By \eqref{splitting}, the reduced analytic function $t\mapsto f(t\eta)$
has distinct zeros tending to zero. It vanishes near zero. Thus
\[
 \gamma(t)=\Psi_v(t\eta+w(t\eta))\in\mathcal M_\beta,\quad
 \gamma(0)=v,\quad\gamma'(0)=\eta.
\]
The chart is injective, so every point on this local curve lies in $C$.

Set $M=\sup_{v\in C}\mu_v$. By \eqref{multiplierupper}, $0<M<\infty$.
By Lemma \ref{multipliercompact}, $C\cap\mathcal M_\beta(M/2)$ is
compact. By continuity, $\mu_v=A(\beta,v)^{-1}$ attains $M$ there.
Choose such a $v$ and its curve $\gamma$. Put
$\mu(t)=A(\beta,\gamma(t))^{-1}$. Since $\mu(t)\le\mu(0)$ on both
sides of zero, $\mu'(0)=0$. Differentiation gives
\[
 P\gamma(t)=\mu(t)N_\beta(\gamma(t)),\qquad
 L_v\eta=\mu'(0)N_\beta(v)=0.
\]
This contradicts Proposition \ref{fourinverse}. Thus $C=\varnothing$.
By Lemmas \ref{nonvanishing} and \ref{endpointcompactall}, using the gap in Theorem \ref{allballlevel} at $\beta_m$, $\mathcal M_\beta$ is compact. It is therefore finite.
\end{proof}

\subsection{Stability powers and the energy branch}
\begin{proposition}[Even local powers]\label{evenpower}
Let $v\in\mathcal M_\beta$, $0<\beta\leq\beta_m$. The least power $p_v$ for which $\delta_\beta\ge c_vd_\beta^{p_v}$ near $v$ on $X$ is an even integer. It equals two if and only if the constrained Hessian has trivial kernel.
\end{proposition}
\begin{proof}
By Theorem \ref{discrete},
$d_\beta(u)=\|u-v\|_H$ for $u$ sufficiently close to $v$.
If $K_v=0$, Theorem \ref{local} gives quadratic growth. For any
unit $e\in T_v$, the path $\Psi_v(te)$ has distance
$|t|+O(t^2)$ and deficit $O(t^2)$, which excludes each smaller power.

If $K_v\ne0$, take a unit generator $\eta$ and write
$h=t\eta+w(t\eta)+z$, $z\in R_v$. The reduced function
$f(t)=F_v(t\eta+w(t\eta))$ is analytic, nonnegative and has
an isolated zero at $t=0$. Since $f'(0)=f''(0)=0$, its expansion is
\[
 f(t)=bt^{2k}+O(|t|^{2k+1}),\qquad b>0,\quad k\geq2.
\]
By \eqref{splitting}, for small $|t|+\|z\|_H$,
\[
 F_v(h)\geq c(|t|^{2k}+\|z\|_H^2)
       \geq c'(|t|+\|z\|_H)^{2k}.
\]
The chart is locally bi-Lipschitz and $w(t\eta)=O(t^2)$.
This gives the sphere estimate. Taking $z=0$ proves optimality.
The amplitude estimate in Theorem \ref{local} extends the same power
to the closed unit ball.
\end{proof}

\begin{proposition}[The quartic term]\label{quartic}
Let $v\in\mathcal M_\beta$ and $\ker(q_v|_{T_v})=\mathbb R\eta$ with
$\|\eta\|_H=1$. Put $F=\delta_\beta\circ\Psi_v$,
$R_v=T_v\cap\eta^\perp$ and $\rho=e^{\beta v^2}$. Define $H_R$ on
$R_v$ and $a\in R_v$ by
\[
 \langle H_R h,z\rangle_H=D^2F(0)[h,z],\qquad
 \langle a,z\rangle_H=D^3F(0)[\eta,\eta,z]\qquad(h,z\in R_v).
\]
Set $W_{v,\eta}=v\rho[v^2-(3+2\beta v^2)\eta^2]$.
Then $y=H_R^{-1}a$ is the unique solution of
\begin{equation}\label{quarticlinear}
 y\in R_v,\qquad q_v(y,z)=\frac{2\beta}{A_v}\int_B W_{v,\eta}z
 \quad(z\in R_v).
\end{equation}
Equivalently, for unique $c,d\in\mathbb R$,
\begin{equation}\label{quarticbordered}
 y\in R_v,\qquad L_vy=\frac{2\beta}{A_v}W_{v,\eta}+cPv+dP\eta .
\end{equation}
For the graph $w$ in Theorem \ref{local}, the reduced deficit $f(t)=F(t\eta+w(t\eta))$ satisfies
\begin{equation}\label{quarticcoefficient}
 f(t)=b_4t^4+O(|t|^5),\qquad
 b_4=\frac1{24}D^4F(0)[\eta,\eta,\eta,\eta]
      -\frac18\langle a,y\rangle_H\geq0.
\end{equation}
Thus $p_v=4$ if $b_4>0$, and $p_v\geq6$ if $b_4=0$.
\end{proposition}
\begin{proof}
By Proposition \ref{adamsangular} and \eqref{bordered}, $\eta$ is radial and smooth.
For $z\in R_v$,
\[
 D^2\Psi_v(0)[\eta,\eta]=-v,\qquad D^2\Psi_v(0)[\eta,z]=0,\qquad
 D^3\Psi_v(0)[\eta,\eta,z]=-z .
\]
Since $J_\beta'(v)[z]=2\beta\int_B v\rho z=0$,
\[
 \begin{aligned}
 J_\beta''(v)[v,z]&=4\beta^2\int_B v^3\rho z,\\
 J_\beta'''(v)[\eta,\eta,z]&=4\beta^2\int_Bv\rho(3+2\beta v^2)\eta^2z,\\
 \langle a,z\rangle_H
 &=J_\beta''(v)[v,z]-J_\beta'''(v)[\eta,\eta,z]
 =4\beta^2\int_B W_{v,\eta}z .
 \end{aligned}
\]
Now \eqref{hessian} and transverse coercivity give \eqref{quarticlinear}. Its residual annihilates $R_v$. The annihilator is spanned by
the independent functionals $Pv$ and $P\eta$, which proves
\eqref{quarticbordered}.

For the fourth derivative put $X=2v\eta$, $Y=\eta^2-v^2$. On the
unit sphere,
\[
 \Psi_v(t\eta)^2-v^2
 =\frac{tX+t^2Y}{1+t^2}
 =tX+t^2Y-t^3X-t^4Y+O(t^5)
 \quad\text{in }L^\infty(B).
\]
Since $D^2F(0)[\eta,\eta]=0$, integrating the quadratic coefficient gives
$\int_B\rho(\beta Y+\beta^2X^2/2)=0$. The fourth coefficient of
$\exp(\beta(\Psi_v(t\eta)^2-v^2))$ equals
\[
 -\beta Y+\beta^2(Y^2/2-X^2)
         +\beta^3X^2Y/2+\beta^4X^4/24 .
\]
Eliminating $\int_B\rho Y$ gives
\[
 \frac{D^4F(0)[\eta,\eta,\eta,\eta]}{24}
 =-\frac{\beta^2}{2}\int_B\rho
      \left(Y^2-X^2+\beta X^2Y+\frac{\beta^2}{12}X^4\right).
\]

Differentiating $\Pi_{R_v}\nabla F(t\eta+w(t\eta))=0$ twice gives
$w(t\eta)=-t^2y/2+O_H(|t|^3)$. The cubic term of $f$ vanishes by nonnegativity and $D^2F(0)[\eta,\cdot]=0$ on $T_v$. Taylor expansion gives
\[
 b_4=\frac{D^4F(0)[\eta,\eta,\eta,\eta]}{24}
 -\frac14\langle a,y\rangle_H+\frac18\langle H_Ry,y\rangle_H .
\]
As $H_Ry=a$, this is \eqref{quarticcoefficient}. Substituting $X,Y$ and $\langle a,y\rangle_H=2\beta A_vq_v(y,y)$ gives
\[
 \begin{aligned}
 b_4={}&\beta^2\int_Bv^2\rho(3+2\beta v^2)\eta^2
       -\frac{\beta^2}{6}\int_B\rho
                   (3+12\beta v^2+4\beta^2v^4)\eta^4\\
       &-\frac{\beta^2}{2}\int_Bv^4\rho
        -\frac{\beta A_v}{4}q_v(y,y).
 \end{aligned}
\]
The alternatives follow from Proposition \ref{evenpower}.
\end{proof}

\begin{proposition}[Stability powers and the order of the energy branch]\label{branchorder}
Let $v_0\in\mathcal M_{\beta_0}$ on $B\subset\mathbb R^{2m}$, where $0<\beta_0\leq\beta_m$, and suppose that its constrained kernel is nonzero. Put $\mu_0=\mu_{v_0}$ and $z_0=\sqrt{\beta_0}\,v_0$. There is a unique local analytic solution branch
\[
 Pz(\mu)=\mu z(\mu)e^{z(\mu)^2},\qquad z(\mu_0)=z_0.
\]
Define $E(\mu)=\|z(\mu)\|_H^2$ and $u(\mu)=z(\mu)/\sqrt{E(\mu)}$. Then $E$ is not locally constant, $E'(\mu_0)=0$, and $u'(\mu_0)\ne0$. If
\[
 E(\mu_0+t)=\beta_0+a t^k+O(|t|^{k+1}),\qquad a\ne0,
\]
is its first nonconstant term, then $k\geq3$ is odd, $a<0$, and the optimal local stability power satisfies
\begin{equation}\label{branchpoweridentity}
 p_{v_0}=k+1
 =1+\operatorname{ord}_{\mu_0}(E-\beta_0)
 =2+\operatorname{ord}_{\mu_0}E'.
\end{equation}
Here $\operatorname{ord}_{\mu_0}$ denotes the order of the first nonzero Taylor term.

Choose the normalized kernel vector $\eta=u'(\mu_0)/c$, where $c=\|u'(\mu_0)\|_H$. In the sphere chart at $v_0$, the reduced deficit has leading coefficient
\begin{equation}\label{branchleadingcoefficient}
 f(\sigma)=b_{p_{v_0}}\sigma^{p_{v_0}}+O(|\sigma|^{p_{v_0}+1}),\qquad
 b_{p_{v_0}}=-\frac{a}{(k+1)\mu_0^2c^{k+1}}>0.
\end{equation}
Consequently the coefficient in Proposition \ref{quartic} also satisfies
\begin{equation}\label{quarticbranchformula}
 b_4=-\frac{E'''(\mu_0)}{24\mu_0^2\|u'(\mu_0)\|_H^4}.
\end{equation}
The nearby normalized stationary branch is analytic in the real variable
\[
 x=\operatorname{sgn}(\beta_0-\beta)|\beta-\beta_0|^{1/k},
\]
and its multiplier obeys
\begin{equation}\label{branchfractionalparameter}
 \mu(\beta)-\mu_0=(-a)^{-1/k}x+O(x^2).
\end{equation}
\end{proposition}
\begin{proof}
Write $N(z)=ze^{z^2}=J'_1(z)/2\in H^*$.
At $(\mu_0,z_0)$ we have $D_z(Pz-\mu N(z))=L_{v_0}$.
Lemma \ref{analytic} and Proposition
\ref{fourinverse} give the unique analytic branch. Differentiating,
\[
 z'(\mu_0)=\mu_0^{-1}L_{v_0}^{-1}Pz_0\ne0,\qquad
 E'(\mu_0)=\frac{2\beta_0}{\mu_0}s_{v_0}=0.
\]
Since $E'=0$ at $\mu_0$, $u'(\mu_0)=z'(\mu_0)/\sqrt{\beta_0}$
belongs to $T_{v_0}$. It spans the kernel by
$L_{v_0}u'(\mu_0)=\mu_0^{-1}Pv_0$.

Along the branch, testing the Euler equation against $z'(\mu)$ yields
\begin{equation}\label{branchvalueidentity}
 \frac{d}{d\mu}J_1(z(\mu))=\frac{E'(\mu)}{\mu}.
\end{equation}
If $E\equiv\beta_0$, then $J_1(z(\mu))\equiv S_{\beta_0}$. The curve
$z(\mu)/\sqrt{\beta_0}$ would consist of extremals and have nonzero
derivative at $\mu_0$, contrary to Theorem \ref{discrete}.
Analyticity gives a finite order $k\geq2$.

Put $t=\mu-\mu_0$ and $\widetilde z=\sqrt{\beta_0/E}\,z=\sqrt{\beta_0}\,u$. Taylor expansion and
\[
 J_1'(z(\mu))[z(\mu)]=\frac{2E(\mu)}{\mu}
\]
give
\[
 J_1(\widetilde z(\mu))
 =J_1(z(\mu))-\frac{E(\mu)-\beta_0}{\mu}
     +O\bigl((E(\mu)-\beta_0)^2\bigr).
\]
By \eqref{branchvalueidentity},
\[
 \frac{d}{d\mu}
 \left(J_1(z(\mu))-\frac{E(\mu)-\beta_0}{\mu}\right)
 =\frac{E(\mu)-\beta_0}{\mu^2}.
\]
Integration gives
\begin{equation}\label{normalizedbranchvalue}
 \begin{aligned}
 J_{\beta_0}(u(\mu))-S_{\beta_0}
 &=\int_{\mu_0}^{\mu}\frac{E(r)-\beta_0}{r^2}\,dr
       +O\bigl((E(\mu)-\beta_0)^2\bigr)\\
 &=\frac{a}{(k+1)\mu_0^2}t^{k+1}+O(|t|^{k+2}).
 \end{aligned}
\end{equation}
The left side is nonpositive for both signs of $t$.
Indeed, $\|u(\mu)\|_H=1$, and the exponent is fixed at $\beta_0$
even when $E(\mu)>\beta_m$. Thus $k\ge3$ is odd and $a<0$.

In the coordinates of Theorem \ref{local}, set $F=\delta_{\beta_0}\circ\Psi_{v_0}$ and write
\[
 \Psi_{v_0}^{-1}(u(\mu_0+t))=\sigma(t)\eta+r(t),\qquad
 r(t)\in R_{v_0}.
\]
Then $\sigma(t)=ct+O(t^2)$. Let $w:K_{v_0}\to R_{v_0}$ be the reducing graph and $f(\sigma)=F(\sigma\eta+w(\sigma\eta))$.

Set $\alpha=\sqrt{\beta_0/E}$. By local analyticity of $N:H\to H^*$,
\[
 \mathcal R(t):=P\widetilde z-\mu N(\widetilde z)
 =\mu\bigl(\alpha N(z)-N(\alpha z)\bigr)
 =O_{H^*}(|t|^k).
\]
Write $h=\sigma(t)\eta+r(t)$. For $\xi\in T_{v_0}$ the vector $D\Psi_{v_0}(h)\xi$ is orthogonal in $H$ to $\widetilde z$. Thus
\[
 DF(h)[\xi]=\frac{2\sqrt{\beta_0}}{\mu}
       \langle\mathcal R(t),D\Psi_{v_0}(h)\xi\rangle,
 \qquad \|DF(h)\|=O(|t|^k).
\]
Set $h_0=\sigma(t)\eta+w(\sigma(t)\eta)$ and $d=h-h_0\in R_{v_0}$.
By continuity of $D^2F$ and transverse coercivity, for some $\rho>0$,
\[
 \rho\|d\|_H^2\le
 \int_0^1D^2F(h_0+s d)[d,d]\,ds
 =DF(h)[d]\le C|t|^k\|d\|_H .
\]
Here $DF(h_0)[d]=0$. Hence $\|d\|_H=O(|t|^k)$ and
\[
 F(h)-f(\sigma(t))=O(\|d\|_H^2)=O(|t|^{2k}).
\]
Since $2k\ge k+2$, \eqref{normalizedbranchvalue} gives
\[
 f(\sigma(t))=-\frac{a}{(k+1)\mu_0^2}t^{k+1}+O(|t|^{k+2}).
\]
Substitute $t=\sigma/c+O(\sigma^2)$ and apply Proposition \ref{evenpower}.
This proves \eqref{branchleadingcoefficient} and \eqref{branchpoweridentity}.
For $k=3$, $a=E'''(\mu_0)/6$. For $k\ge5$, both $E'''(\mu_0)$
and $b_4$ vanish. This proves \eqref{quarticbranchformula}.

Write $\beta_0-E(\mu_0+t)=t^k B(t)$ with $B$ analytic and
$B(0)=-a>0$. The map $t\mapsto tB(t)^{1/k}$ has nonzero derivative
at zero. Inverting it gives \eqref{branchfractionalparameter}.
For small $t\ne0$, $E'(\mu_0+t)=ka t^{k-1}+O(t^k)<0$.
Thus $E(\mu)=\beta$ has exactly one nearby solution. At
$\beta_0=\beta_m$ we use only the admissible half $\beta\leq\beta_m$
when interpreting this curve in the variational problem.
\end{proof}

If $v$ is nondegenerate, \eqref{slopeformula} after rescaling gives
$E'(\mu_v)=2\beta s_v/\mu_v<0$. Thus the order of $E-\beta$ is
one and $p_v=2$.

\begin{proposition}[Vanishing rate of the constrained spectral gap]\label{spectralrate}
Use the notation of Proposition \ref{branchorder}. Put $k=p_{v_0}-1$
and $c=\|u'(\mu_0)\|_H$. Let $0<\beta\leq\beta_m$ be sufficiently
close to $\beta_0$, with $\beta\ne\beta_0$, and set
$v_\beta=u(\mu(\beta))$, $E(\mu(\beta))=\beta$. Then
$q_{v_\beta}$ is coercive on $T_{v_\beta}$. If
\[
 \lambda_\beta=\inf_{h\in T_{v_\beta},\ \|h\|_H=1}q_{v_\beta}(h,h),
 \qquad \nu_\beta=\frac{2\beta}{\mu(\beta)}\lambda_\beta,
\]
then
\begin{equation}\label{spectralrateformula}
 \begin{aligned}
 \lambda_\beta&\sim
 \frac{k(-a)^{1/k}}{2\beta_0\mu_0c^2}
       |\beta-\beta_0|^{(k-1)/k},\\
 \nu_\beta&\sim
 \frac{k(-a)^{1/k}}{\mu_0^2c^2}
       |\beta-\beta_0|^{(k-1)/k}.
 \end{aligned}
\end{equation}
The exponent is $(p_{v_0}-2)/(p_{v_0}-1)$. At $\beta_0=\beta_m$,
both limits in \eqref{spectralrateformula} are taken as
$\beta\uparrow\beta_m$. Here $\nu_\beta$ is the lowest Hessian
eigenvalue of $w\mapsto J_\beta(v_\beta)-J_\beta(w)$ restricted
to the unit sphere at $v_\beta$. In the closed ball,
\[
 \lim_{\rho\downarrow0}\inf_{\substack{\|w\|_H\leq1\\0<\|w-v_\beta\|_H<\rho}}
 \frac{J_\beta(v_\beta)-J_\beta(w)}{\|w-v_\beta\|_H^2}
 =\frac{\nu_\beta}{2}.
\]
The conclusion holds even if $v_\beta$ fails to maximize $J_\beta$.
\end{proposition}
\begin{proof}
Set $\mu=\mu_0+t$, $u=u(\mu)$ and
\[
 A_\mu=P^{-1}\bigl(P-\mu e^{z(\mu)^2}(1+2z(\mu)^2)\bigr),
 \qquad \Pi_\mu h=h-\langle h,u\rangle_Hu.
\]
Since $A_\mu=I-(\mu/2)P^{-1}J_1''(z(\mu))$, Lemma
\ref{analytic} gives analyticity in operator norm.
The operators are self-adjoint and invertible near
$\mu_0$. On the fixed space $H$, set
\[
 B_\mu=\Pi_\mu A_\mu\Pi_\mu+I-\Pi_\mu.
\]
By transverse coercivity at $v_0$, choose $0<d<1/3$ with
\[
 \mathrm{spec}(B_{\mu_0})\subset\{0\}\cup[3d,\infty),
 \qquad 2d\|A_{\mu_0}^{-1}\|<1.
\]
The eigenvalue $0$ is simple by Proposition \ref{fourinverse}.
For small $|t|$, $\|B_\mu-B_{\mu_0}\|<d$. The Riesz projection
on $|\zeta|=d$ is continuous at $\mu_0$ and has rank one.
The remaining spectrum lies in $[2d,\infty)$. Since $B_\mu u=u$,
the small eigenvalue belongs to the compression on $T_u$.

For $\mu$ close to $\mu_0$ we also have $d\|A_\mu^{-1}\|<1$.
Thus $A_\mu-\lambda I$ is invertible for $|\lambda|\le d$.
The compressed eigenvalue equation is equivalent to
\[
 (A_\mu-\lambda I)h=b u,\qquad \langle h,u\rangle_H=0.
\]
A nonzero eigenvector requires $b\ne0$ and then
$h=b(A_\mu-\lambda I)^{-1}u$.
Conversely, this vector with $b=1$ solves the compressed equation
whenever it is orthogonal to $u$. Thus the eigenvalue satisfies
\[
 G(\mu,\lambda):=\langle u,(A_\mu-\lambda I)^{-1}u\rangle_H=0.
\]
Differentiating $Pz=\mu ze^{z^2}$ gives
\[
 z'(\mu)=\frac{\sqrt{E(\mu)}}{\mu}A_\mu^{-1}u,
 \qquad
 G(\mu,0)=\frac{\mu E'(\mu)}{2E(\mu)}.
\]
At $\mu_0$, $E'=0$ and $A_{\mu_0}^{-1}v_0=\mu_0u'(\mu_0)$, so
\[
 \partial_\lambda G(\mu_0,0)
 =\|A_{\mu_0}^{-1}v_0\|_H^2=\mu_0^2c^2>0.
\]
The implicit function theorem gives $G(\mu,\lambda(\mu))=0$.
Dividing $-G(\mu,0)$ by
$\int_0^1\partial_\lambda G(\mu,s\lambda(\mu))\,ds$
yields
\[
 \lambda(\mu)\sim-\frac{E'(\mu)}{2\beta_0\mu_0c^2}
 \sim\frac{k(-a)}{2\beta_0\mu_0c^2}|t|^{k-1}.
\]
For $0<|t|\ll1$ this eigenvalue lies in $(0,d)$ and is the lowest
one on $T_u$. Since
\[
 |t|\sim(-a)^{-1/k}|\beta-\beta_0|^{1/k},
\]
we obtain the first line of \eqref{spectralrateformula}.
Testing the stationary equation at $v_\beta$ gives
$A_{v_\beta}=1/\mu(\beta)$. The Hessian in \eqref{hessian}
has the additional factor $2\beta/\mu(\beta)$, proving the second line.

For fixed $\beta$ and $y=\Psi_{v_\beta}(h)$,
\[
 J_\beta(v_\beta)-J_\beta(y)=\frac{\beta}{\mu(\beta)}q_{v_\beta}(h,h)
       +o(\|h\|_H^2),\qquad
 \|y-v_\beta\|_H^2=\|h\|_H^2+o(\|h\|_H^2).
\]
The expansion gives a lower limit of at least $\nu_\beta/2$.
Taking $h$ along the lowest eigendirection gives equality.
For $ry\to v_\beta$ with $r\le1$,
\[
 \begin{aligned}
 J_\beta(y)-J_\beta(ry)&=\left(\frac{2\beta}{\mu(\beta)}+o(1)\right)(1-r),\\
 \|ry-v_\beta\|_H^2&=r\|y-v_\beta\|_H^2+(1-r)^2 .
 \end{aligned}
\]
The positive linear term dominates $(\nu_\beta/2)(1-r)^2$ near $r=1$, proving the same lower bound on the closed ball.
\end{proof}

\begin{remark}[Curvature of a maximizing branch]\label{valuecurvature}
Suppose the stationary branch in Proposition \ref{spectralrate}
consists of global extremals on a one-sided interval in $(0,\beta_m)$
with endpoint $\beta_0$. Along this interval,
\[
 S_\beta'=\frac1{\mu(\beta)},\qquad
 S_\beta''=-\frac1{\mu(\beta)^2E'(\mu(\beta))}
 \sim\frac{|\beta-\beta_0|^{-(k-1)/k}}
            {k\mu_0^2(-a)^{1/k}}.
\]
Indeed, $\langle v_\beta,\partial_\beta v_\beta\rangle_H=0$ gives
$S'_\beta=A_{v_\beta}$. Differentiating $\mu(\beta)^{-1}$ and using
$E'(\mu(\beta))\mu'(\beta)=1$ gives the second identity.
Multiplication by \eqref{spectralrateformula} yields
\[
 \nu_\beta S_\beta''\longrightarrow\frac1{\mu_0^4c^2}.
\]
\end{remark}

\section{Global stability and parameter structure}\label{seccompact}
\subsection{Global powers and uniform estimates}\label{secsmall}
Let $\Omega\subset\mathbb R^{2m}$ be smooth and bounded.

\begin{proposition}[Globalization]\label{global}
Fix $0<\beta\le\beta_m$ and put $X=\{u\in H_0^m(\Omega):\|u\|_H\le1\}$.
The following conditions are equivalent.
\begin{enumerate}
\item Either $\beta<\beta_m$ or $\beta=\beta_m$ and $S_{\beta_m}>C_0(\Omega)$.
\item Every maximizing sequence in $X$ is precompact in $H$.
\item The set $\mathcal M_\beta$ is nonempty and compact, and for
some $c>0$ and finite $p\ge2$,
\[
 \delta_\beta(u)\ge c d_\beta(u)^p\qquad(u\in X).
\]
\end{enumerate}
Under these conditions $p=2$ is admissible exactly when the manifold
condition in Theorem \ref{local} holds at every extremal.
\end{proposition}
\begin{proof}
Lemmas \ref{nonvanishing} and \ref{endpointcompactall} give
(1)$\Rightarrow$(2). Assume (2). Continuity of $J_\beta$ gives
attainment and compactness of $\mathcal M_\beta$.
Cover $\mathcal M_\beta$ by finitely many neighborhoods $U_i$
from Theorem \ref{local}. For $p=\max_i p_i$ we have on $U_i$
\[
 \delta_\beta(u)\ge c_i d_\beta(u)^{p_i}
 \ge c_i2^{p_i-p}d_\beta(u)^p .
\]
On the complement of the union, (2) bounds the deficit away from
zero. Since $d_\beta\le2$, this proves (3). Theorem \ref{local}
gives the quadratic criterion. Conversely, (3) forces every maximizing
sequence to approach a compact set, proving (2).

For (2)$\Rightarrow$(1) it remains to consider $\beta=\beta_m$.
Suppose $C_0(\Omega)=S_{\beta_m}$. Choose a dense sequence
$(e_k)$ in $H$. For each $j$, choose a weakly null sequence in
$X$ with upper limiting value above $S_{\beta_m}-1/(2j)$.
Select a term $u_j$ satisfying
\[
 J_{\beta_m}(u_j)>S_{\beta_m}-1/j,\qquad
 |\langle u_j,e_k\rangle_H|<1/j\quad(1\le k\le j).
\]
Then $u_j\rightharpoonup0$ by density. A strongly convergent
subsequence would give $S_{\beta_m}=|\Omega|$, a contradiction.
\end{proof}

Except in Proposition \ref{twoballconstant} we now take $\Omega=B$.
Write
\[
 C_{\mathrm{BE}}(\beta)=
 \inf_{\substack{\|u\|_H\leq1\\d_\beta(u)>0}}
 \frac{S_\beta-J_\beta(u)}{d_\beta(u)^2}.
\]

We adapt the rotation argument of Guo--Liu \cite{GuoLiu}.
By Lemma \ref{boggio} the first eigenvalue is simple and its
eigenfunction can be chosen positive.

\begin{theorem}[The best constant at small exponents]\label{small}
Let $\lambda_1<\lambda_2$ be the first two Dirichlet eigenvalues of $P$
on $B$, and let $\phi_1>0$ be its
$H$-normalized first eigenfunction. For all sufficiently small
$\beta>0$, $\mathcal M_\beta=\{\pm v_\beta\}$, where the positive
branch $v_\beta$ extends analytically to $v_0=\phi_1$. Moreover,
\[
 \begin{aligned}
 C_{\mathrm{BE}}(\beta)&=\frac{\beta}{2}
       (\lambda_1^{-1}-\lambda_2^{-1})+O(\beta^2),\\
 \lim_{\rho\downarrow0}
 \inf_{\substack{u\in X\\0<d_\beta(u)<\rho}}
 \frac{\delta_\beta(u)}{d_\beta(u)^2}
 &=\beta(\lambda_1^{-1}-\lambda_2^{-1})+O(\beta^2)
       \qquad(\beta\downarrow0).
 \end{aligned}
\]
\end{theorem}
\begin{proof}
Write $a=\lambda_1^{-1}$, $b=\lambda_2^{-1}$ and put
\[
 G_\beta(u)=\frac{J_\beta(u)-|B|}{\beta},\qquad G_0(u)=\|u\|_2^2.
\]
We first prove
\begin{equation}\label{uniformperturbation}
 \|G_\beta-G_0\|_{C^2(\{\|u\|_H\leq1\})}\leq C\beta.
\end{equation}
Choose $\sigma>0$ with $8\sigma<\beta_m$. For $\|z\|_H\le2$ in the complexified space, H\"older's inequality and Adams' inequality applied to the real and imaginary parts bound $\int_Be^{\sigma|z|^2}$ uniformly. Thus
\[
 G_\beta(z)=\sum_{j\ge1}\frac{\beta^{j-1}}{j!}\int_B z^{2j},
 \qquad \frac{1}{j!}\left|\int_B z^{2j}\right|\le C\sigma^{-j}.
\]
The series defines a jointly analytic extension near $\{0\}\times X$. For $|\beta|\le\sigma/2$ the tail from $j=2$ is $O(|\beta|)$ on $\|z\|_H\le2$. Cauchy's estimates give \eqref{uniformperturbation}.

Choose the sign of $u$ so that $q=\langle u,\phi_1\rangle_H\geq0$.
For $\|u\|_H\leq1$, the spectral theorem yields
\[
 \|u\|_2^2\leq aq^2+b(\|u\|_H^2-q^2),\qquad
 D_0(u):=a-\|u\|_2^2\geq(a-b)(1-q^2).
\]
Put $d_0(u)=\min_\pm\|u\mp\phi_1\|_H$. Then
\[
 d_0(u)^2=1+\|u\|_H^2-2q\leq2(1-q),\qquad
 \inf_{d_0(u)>0,\ \|u\|_H\leq1}\frac{D_0(u)}{d_0(u)^2}
     =\frac{a-b}{2}.
\]
Equality is attained at an $H$-normalized second eigenfunction.
For $z\perp_H\phi_1$,
\[
 -D^2(G_0\circ\Psi_{\phi_1})(0)[z,z]
 =2(a\|z\|_H^2-\|z\|_2^2)\ge2(a-b)\|z\|_H^2 .
\]
Apply the analytic implicit function theorem to
$\nabla(G_\beta\circ\Psi_{\phi_1})$ at $(0,0)$. This gives a unique
local critical branch $v_\beta$ on the unit sphere, with
$\|v_\beta-\phi_1\|_H=O(\beta)$. At $-\phi_1$ the branch is $-v_\beta$.
Lemma \ref{nonvanishing} gives attainment for $0<\beta<\beta_m$.
Every maximizer $w$ of $G_\beta$ satisfies
\[
 \tfrac12(a-b)d_0(w)^2\le D_0(w)
 \le 2\sup_X|G_\beta-G_0|=O(\beta)
\]
by \eqref{uniformperturbation}. Local uniqueness and sign symmetry give
$\mathcal M_\beta=\{\pm v_\beta\}$. Proposition \ref{sign} gives $v_\beta>0$.

Let $U_\beta$ be the rotation taking $\phi_1$ to $v_\beta$ in their
span and the identity on its orthogonal complement. If $v_\beta=\phi_1$,
use the identity. Then $\|U_\beta-I\|=O(\beta)$ and
$d_\beta(U_\beta u)=d_0(u)$. Put
$R_\beta=G_\beta\circ U_\beta-G_0$. Since $G_0$ is a bounded
quadratic form, \eqref{uniformperturbation} gives
$\|R_\beta\|_{C^2(\{\|u\|_H\leq1\})}\leq C\beta$.
The restriction of $DR_\beta(\phi_1)$ to $\phi_1^\perp$ vanishes
by stationarity. For $q\geq0$, Taylor's formula now gives
\[
 |R_\beta(\phi_1)-R_\beta(u)|
 \leq C\beta\bigl(1-q+\|u-\phi_1\|_H^2\bigr)
 \leq \frac{3C\beta}{a-b}D_0(u).
\]
Evenness gives the same estimate for either sign of $u$.
For $d_0(u)>0$ this gives, uniformly in $u\in X$,
\[
 \frac{\delta_\beta(U_\beta u)}{\beta d_\beta(U_\beta u)^2}
 =(1+O(\beta))\frac{D_0(u)}{d_0(u)^2}.
\]
The infimum gives the first formula. For the second use
\[
 \frac{D_0(u)}{d_0(u)^2}\ge (a-b)\frac{1+q}{2},
 \qquad q\longrightarrow1\quad\text{as }d_0(u)\to0
\]
after the choice of sign. Equality holds along
$u=(\phi_1+t\phi_2)/\sqrt{1+t^2}$ for any $H$-normalized second
eigenfunction $\phi_2$ and $t\ne0$. Let $t\to0$.
\end{proof}

\begin{theorem}[Finiteness of the exceptional set]\label{exceptional}
On $B=B^{2m}$ define the subcritical exceptional set
\[
 \mathcal E=\{\beta\in(0,\beta_m):
       \text{some }v\in\mathcal M_\beta\text{ has a nonzero constrained kernel}\}.
\]
There are finitely many degenerate extremal pairs over $(0,\beta_m]$.
In particular $\mathcal E$ is finite.
\end{theorem}
\begin{proof}
By Theorem \ref{small}, $C_{\mathrm{BE}}(\beta)>0$ for $0<\beta<\varepsilon$
with some $\varepsilon>0$. Proposition \ref{evenpower} excludes degeneracy
there. Over $[\varepsilon,\beta_m]$ the set of extremal pairs is compact
by Lemmas \ref{parametercompact} and \ref{endpointcompactall} and
Theorem \ref{allballlevel}. The multiplier is continuous on this set.

If the set of degenerate pairs were infinite, compactness would give
distinct such pairs with
\[
 (\beta_j,v_j)\longrightarrow(\beta_0,v_0)
 \quad\text{in }[\varepsilon,\beta_m]\times H,\qquad
 v_0\in\mathcal M_{\beta_0}.
\]
Write $\mu_j=\mu_{v_j}$ and $\mu_0=\mu_{v_0}$.
By Proposition \ref{fourinverse} and the analytic implicit
function theorem, $Pz=\mu ze^{z^2}$ defines a unique local branch
through $z(\mu_0)=\sqrt{\beta_0}\,v_0$. At each nearby extremal pair on this branch,
\begin{equation}\label{branchenergyslope}
 E'(\mu)=\frac{2\beta}{\mu}\langle Pv,L_v^{-1}Pv\rangle
        =\frac{2\beta}{\mu}s_v,\qquad E(\mu)=\|z(\mu)\|_H^2.
\end{equation}
For all large $j$,
\[
 \sqrt{\beta_j}v_j=z(\mu_j),\qquad \beta_j=E(\mu_j),\qquad E'(\mu_j)=0 .
\]
Equality of two multipliers would give identical pairs. Thus the
zeros of $E'$ accumulate at $\mu_0$. Analyticity forces $E$ to be
locally constant. This contradicts Proposition \ref{branchorder}
if $v_0$ is degenerate and \eqref{branchenergyslope} otherwise.
\end{proof}
On the small-exponent branch of Theorem \ref{small}, put
$M_4=\int_B\phi_1^4$. Then
\[
 \mu(\beta)=\lambda_1-\lambda_1^2 M_4\beta+O(\beta^2),
 \qquad
 s_{v_\beta}=-\frac{1}{2\lambda_1 M_4\beta}+O(1)
 \quad (\beta\downarrow0).
\]
Indeed, normalization and $P\phi_1=\lambda_1\phi_1$ give
$\lambda_1\int_B\phi_1 v'_0=\langle\phi_1,v'_0\rangle_H=0$. Differentiating
$A(\beta)=\int_Bv_\beta^2 e^{\beta v_\beta^2}$ at zero gives
\[
 A(0)=\lambda_1^{-1},\qquad
 A'(0)=2\int_B\phi_1v'_0+\int_B\phi_1^4=M_4 .
\]
Taking the reciprocal gives the expansion of $\mu$. For each small
$\beta>0$, the rescaled branch satisfies $E(\mu(\beta))=\beta$.
Formula \eqref{branchenergyslope} yields
$s_{v_\beta}=\mu(\beta)/(2\beta\mu'(\beta))$.

\begin{proof}[Proof of Theorems \ref{mainfour} and \ref{mainstability}]
Proposition \ref{fourinverse} and Theorems \ref{discrete}
and \ref{exceptional} prove Theorem \ref{mainfour}.
Propositions \ref{evenpower}, \ref{branchorder} and \ref{spectralrate}
give the local powers and the constrained spectral gap.
Fix $0<\beta\le\beta_m$. Compactness follows from Lemma
\ref{nonvanishing} in the subcritical range and from Theorem
\ref{allballlevel} and Lemma \ref{endpointcompactall} at the endpoint.
The finite cover in Proposition \ref{global} gives
\[
 \delta_\beta(u)\ge c_\beta d_\beta(u)^{p_\beta}
 \quad(u\in X),\qquad p_\beta=\max_{v\in\mathcal M_\beta}p_v.
\]
Choose $v$ attaining this maximum. By Proposition \ref{adamsangular},
$v$ is radial. If $K_v=\{0\}$, take a radial unit vector $e\in T_v$
and set $u_t=\Psi_v(te)$.
If $K_v\ne\{0\}$, let $\eta$ be a unit generator of $K_v$.
It is radial by the same proposition. Rotations preserve the projected
equation for $w(t\eta)$, so uniqueness implies that $w(t\eta)$ is radial.
Thus $u_t=\Psi_v(t\eta+w(t\eta))$ is radial as well.
In either case Proposition \ref{evenpower} gives
\[
 d_\beta(u_t)\sim |t|,\qquad \delta_\beta(u_t)\asymp |t|^{p_\beta}.
\]
Thus no smaller power works even for radial functions.
By Proposition \ref{evenpower}, $p_\beta=2$ if and only if every
extremal at $\beta$ is nondegenerate. Only finitely many pairs
contribute powers greater than two by Theorem \ref{exceptional}.
This bounds the powers uniformly. The constants $c_\beta$ may depend
on $\beta$.
\end{proof}

\begin{theorem}[Uniform angular coercivity along all Adams extremals]
\label{uniformangular}
For each $m\geq2$ there is $\gamma_m^{\mathrm{ang}}>0$ such that
\[
 q_v(h,h)\geq\gamma_m^{\mathrm{ang}}\|h\|_H^2
 \qquad\bigl(0<\beta\leq\beta_m,\ v\in\mathcal M_\beta,
                \ h\in H_{\mathrm{ang}}\bigr).
\]
\end{theorem}
\begin{proof}
For $V\in L^p(B)$, $p>1$, put
\[
 \gamma(V)=\inf_{h\in H_{\mathrm{ang}},\ \|h\|_H=1}
        \left(1-\int_B Vh^2\right).
\]
With $p'=p/(p-1)$ the embedding $H\hookrightarrow L^{2p'}$ gives
\[
 |\gamma(V)-\gamma(W)|
 \leq\sup_{\|h\|_H=1}\left|\int_B(V-W)h^2\right|
 \leq C_p\|V-W\|_p.
\]
Suppose $\gamma(V_{v_j})\to0$ for some extremal pairs $(\beta_j,v_j)$.
Pass to a subsequence with $\beta_j\to\beta_0\in[0,\beta_m]$.
Up to sign and extraction, Lemmas \ref{parametercompact}
and \ref{endpointcompactall} and Theorem \ref{small} yield
\[
 v_j\to v\ \text{in }H,\qquad
 v\in\mathcal M_{\beta_0}\ \text{if }\beta_0>0,\qquad
 v=\phi_1\ \text{if }\beta_0=0 .
\]
Lemma \ref{analytic} bounds $\int_B e^{Qv_j^2}$ for every fixed $Q>0$.
Take $Q>(p+1)\beta_m$. By continuity of the multipliers and Vitali's
theorem,
\[
 V_{v_j}\to V\ \text{in }L^p(B),\qquad
 V=\begin{cases}V_v,&\beta_0>0,\\ \lambda_1,&\beta_0=0.\end{cases}
\]
In the first case $\gamma(V)>0$ by Theorem \ref{mainangular}.
In the second, $H_{\mathrm{ang}}\subset\phi_1^\perp$ gives
$\gamma(V)\ge1-\lambda_1/\lambda_2>0$.
Both contradict $\gamma(V)=0$.
\end{proof}

\subsection{Extremal branches and the best quadratic constant}
We compare the stationary branches through the extremals at a fixed
exponent. We then estimate the best quadratic constant if a branch
ceases to maximize while its constrained Hessian remains coercive.

\begin{theorem}[Finite analytic branches and changes of maximizer]\label{finitebranches}\label{mainbranches}
Put $\beta_*=\beta_m$. There is a finite set
$\Sigma\subset(0,\beta_*)$ containing the subcritical exceptional
set $\mathcal E$ with the following properties.
\begin{enumerate}
\item On each connected component $I$ of $(0,\beta_*)\setminus\Sigma$, there are distinct real analytic maps $v_{I,j}:I\to H_0^m(B)$, $1\leq j\leq N_I$, such that
\[
 \mathcal M_\beta=\{\pm v_{I,1}(\beta),\ldots,
                         \pm v_{I,N_I}(\beta)\},\qquad \beta\in I,
\]
where each $v_{I,j}(\beta)$ is positive. The cardinalities $|\mathcal M_\beta|$ are uniformly bounded on $(0,\beta_*)$.
\item Every branch has a strong energy limit at each endpoint of $I$. At a positive endpoint $\beta_0\leq\beta_*$ with limit $v_0$, the branch is analytic in the real root $(\beta_0-\beta)^{1/(p_{v_0}-1)}$. At $\beta_0=0$, the positive branch and its negative extend analytically as in Theorem \ref{small}.
\item The function $\beta\mapsto S_\beta$ is real analytic on each $I$. At each fixed $\beta\in I$, all extremals in $\mathcal M_\beta$ have the same multiplier, and
\begin{equation}\label{valuebranchderivative}
 S_\beta'=A_{v_{I,j}(\beta)}=\mu_{v_{I,j}(\beta)}^{-1}
 \qquad(\beta\in I).
\end{equation}
At every $\beta_0\in(0,\beta_*)$, the one-sided derivatives satisfy
\begin{equation}\label{valueonesided}
 S'_-(\beta_0)=\min_{v\in\mathcal M_{\beta_0}}A_v,
 \qquad
 S'_+(\beta_0)=\max_{v\in\mathcal M_{\beta_0}}A_v.
\end{equation}
\end{enumerate}
\end{theorem}
\begin{proof}
Choose $0<\varepsilon<\beta_*$ in the range of Theorem \ref{small}.
Lemmas \ref{parametercompact} and \ref{endpointcompactall} give compactness of
\[
 \{(\beta,v):\varepsilon\leq\beta\leq\beta_*,\quad v\in\mathcal M_\beta,\ v>0\}.
\]
Indeed, a strong limit of positive extremals is nonnegative and has norm one.
Proposition \ref{sign} makes it positive. Each fiber is finite by
Theorem \ref{discrete}.

Fix $0<\beta_0\leq\beta_*$ and list its positive extremals as
$v_1,\ldots,v_N$. At $z_i(\mu_i)=\sqrt{\beta_0}v_i$, with
$\mu_i=\mu_{v_i}$, let $z_i$ be the analytic multiplier branch and
$E_i(\mu)=\|z_i(\mu)\|_H^2$. For $k_i=p_{v_i}-1$,
\eqref{branchenergyslope} and Proposition \ref{branchorder} give
\[
 \beta_0-E_i(\mu)=(\mu-\mu_i)^{k_i}a_i(\mu),
 \qquad k_i\text{ odd},\qquad a_i(\mu_i)>0.
\]
With $\sigma_i=(\mu-\mu_i)a_i(\mu)^{1/k_i}$, the map
$\mu\mapsto\sigma_i$ has a local analytic inverse $m_i$ and
$E_i=\beta_0-\sigma_i^{k_i}$. Set
\[
 \sigma_i=(\beta_0-\beta)^{1/k_i},\qquad
 \mu_i(\beta)=m_i(\sigma_i),\qquad
 v_i(\beta)=z_i(\mu_i(\beta))/\sqrt\beta .
\]
The root is real and the normalized stationary branch is analytic in
$\sigma_i$. Testing its equation against $v_i(\beta)$ gives
$\mu_i(\beta)A_{v_i(\beta)}=1$.

Write $Q_i(\beta)=J_\beta(v_i(\beta))$.
Since $E_i(\mu_i(\beta))=\beta$,
\[
 \|v_i(\beta)\|_H=1,\qquad Q_i(\beta)\le S_\beta
 \qquad(1\le i\le N).
\]
Conversely, $A(\beta,v)$
is analytic and positive for $v\ne0$. Choose disjoint neighborhoods
$U_i$ of $v_i$ with $\int_B v\phi_1>0$ on $U_i$.
By continuity, we may shrink them so that
\[
 v\in U_i,\quad|\beta-\beta_0|\text{ small}
 \quad\Rightarrow\quad
 (A(\beta,v)^{-1},\sqrt\beta\,v)
 \ \text{lies in the local uniqueness region of }z_i .
\]
Every nearby positive extremal belongs to some $U_i$ by compactness.
For such an extremal, $\sqrt\beta\,v=z_i(A(\beta,v)^{-1})$.
The unique real root above gives $A(\beta,v)^{-1}=\mu_i(\beta)$.
Thus $v=v_i(\beta)$. Conversely, any candidate of value $S_\beta$
is positive by Proposition \ref{sign} and the choice of $U_i$.
We have proved
\[
 S_\beta=\max_{1\le i\le N} Q_i(\beta).
\]
Set $K=\operatorname{lcm}(k_1,\ldots,k_N)$ and
$s=(\beta_0-\beta)^{1/K}$. Since $\sigma_i=s^{K/k_i}$,
each $Q_i$ is analytic in $s$. Each difference $Q_i-Q_j$ either
vanishes identically or equals $c_{ij}s^{r_{ij}}+O(s^{r_{ij}+1})$,
with $c_{ij}\ne0$. Since $K$ is odd, all these differences have fixed signs on
each punctured side. In particular, the set of maximizing indices is
constant on each side. This applies on the left at $\beta_*$ as well.
Near zero Theorem \ref{small} gives only one positive branch.

Adjoin to $\mathcal E$ each $\beta_0\in(0,\beta_*)$ at which some
branch through an extremal fails to maximize on one or both
punctured sides. Call the resulting set $\Sigma$.
For $\beta\ne\beta_0$ sufficiently close to $\beta_0$, each candidate
satisfies $E_i'(\mu_i(\beta))\ne0$ by the factorization above.
Its stationary graph is locally unique there. The fixed maximizing
indices exclude any further change on the same punctured side.
This rules out accumulation at any $0<\beta_0\le\beta_*$.
Theorem \ref{small} excludes accumulation at zero. Together with Theorem \ref{exceptional} this proves $|\Sigma|<\infty$.

On each component $I$ the nondegenerate local graphs are disjoint.
Their projection onto $I$ is a local homeomorphism with finite fibers.
Compactness over closed subintervals makes it proper. It is therefore
a finite covering, trivial since $I$ is an interval. Near each positive
endpoint, a connected branch stays in one of the disjoint neighborhoods
above. Its root parametrization gives the strong limit.
At zero use Theorem \ref{small}. The finitely many $N_I$ and
finite fibers over $\Sigma$ give the cardinality bound.

On a punctured side each candidate has $\|v_i(\beta)\|_H=1$. Thus
\[
 Q_i'(\beta)=A_{v_i(\beta)}
  +\frac{2\beta}{\mu_i(\beta)}
     \langle v_i(\beta),v_i'(\beta)\rangle_H
 =\frac{1}{\mu_i(\beta)}.
\]
By continuity of its multiplier $\mu_i(\beta)$, integration on either side gives
\[
 Q_i(\beta_0+h)=S_{\beta_0}+\frac{h}{\mu_i}+o(|h|).
\]
The remainder is uniform in the finite index set. Maximizing gives
the largest slope for $h>0$ and the smallest for $h<0$.
This proves \eqref{valueonesided}. On each $I$ every
maximizing branch has value $S_\beta$, which gives \eqref{valuebranchderivative}.
\end{proof}

\begin{proposition}[Degeneracy and regularity of the optimal value]\label{valueregularity}
Fix $0<\beta_0<\beta_m$. The function $\beta\mapsto S_\beta$ is differentiable at $\beta_0$ if and only if all extremals in $\mathcal M_{\beta_0}$ have the same multiplier. It belongs to $C^{1,1}$ on a neighborhood of $\beta_0$ if and only if, in addition, every such extremal is constrained nondegenerate.

Suppose the common multiplier is $\mu_0$ and at least one extremal is degenerate. Put
\[
 k=\max_{v\in\mathcal M_{\beta_0}}(p_v-1)\geq3.
\]
For each extremal with $p_v=k+1$, write its multiplier branch as
\[
 E_v(\mu_0+t)=\beta_0+a_vt^k+O(|t|^{k+1}),\qquad a_v<0,
\]
and set
\[
 K=\max_{p_v=k+1}\frac{k}{(k+1)\mu_0^2(-a_v)^{1/k}}>0.
\]
Then, as $h\to0$,
\begin{equation}\label{valuecusp}
 S_{\beta_0+h}
 =S_{\beta_0}+\frac{h}{\mu_0}
       +K|h|^{1+1/k}+o(|h|^{1+1/k}).
\end{equation}
The function $S$ is $C^1$ near $\beta_0$, and
\[
 S'_{\beta_0+h}
 =\frac1{\mu_0}+\frac{k+1}{k}K\operatorname{sgn}(h)|h|^{1/k}
       +o(|h|^{1/k}).
\]
Its derivative is locally H\"older continuous with exponent $1/k$, and no larger exponent holds at $\beta_0$.
\end{proposition}
\begin{proof}
By \eqref{valueonesided}, differentiability is equivalent to equality of
all multipliers. Assume their common value is $\mu_0$. On the candidate
branch through $v$, put $k_v=p_v-1$ and let $a_v<0$ be the first
coefficient of $E_v(\mu_0+t)-\beta_0$ as in the proof of Theorem
\ref{finitebranches}. For $h=\beta-\beta_0$ the inverse branch satisfies
\[
 \mu(\beta)-\mu_0=-(-a_v)^{-1/k_v}\operatorname{sgn}(h)|h|^{1/k_v}
                   +O(|h|^{2/k_v}).
\]
Write $Q_v(\beta)=J_\beta(v(\beta))$ and
$B_v=[\mu_0^2(-a_v)^{1/k_v}]^{-1}$. Using $Q_v'=1/\mu(\beta)$
and integrating from $0$ to $h$, we find
\[
 \begin{aligned}
 Q'_v(\beta_0+h)-\mu_0^{-1}
    &= B_v\operatorname{sgn}(h)|h|^{1/k_v}+O(|h|^{2/k_v}),\\
 Q_v(\beta_0+h)-S_{\beta_0}-h/\mu_0
    &=\frac{k_v B_v}{k_v+1}|h|^{1+1/k_v}+O(|h|^{1+2/k_v}).
 \end{aligned}
\]
Suppose $k=\max_v k_v>1$. Divide the second line by $|h|^{1+1/k}$.
The limit is zero for $k_v<k$ and $kB_v/(k+1)$ for $k_v=k$.
Taking the maximum over the finite family gives \eqref{valuecusp}.
Every branch selected on a punctured side must attain that limiting
coefficient $K>0$. Its first line gives the expansion for $S'$.
Analyticity of $1/\mu(\beta)$ in the real $k$th root yields the
$1/k$-H\"older bound on either side and across zero. The nonzero
coefficient excludes every larger exponent.

For $k>1$, \eqref{valuecusp} precludes $C^{1,1}$ regularity.
When all $k_v=1$, the selected one-sided analytic values have bounded
second derivatives and the same first derivative $1/\mu_0$ at
$\beta_0$. They therefore define a $C^{1,1}$ function across $\beta_0$.
\end{proof}

\begin{proposition}[Uniform quadratic estimates away from changes of branch]\label{uniformawaybranches}
With $\Sigma$ as in Theorem \ref{finitebranches}, let $K$ be a compact subset of $(0,\beta_*)\setminus\Sigma$. There is $c_K>0$ such that
\[
 S_\beta-J_\beta(u)\geq c_K
       \operatorname{dist}_H(u,\mathcal M_\beta)^2
 \qquad(\beta\in K,\ \|u\|_H\leq1).
\]
\end{proposition}
\begin{proof}
Lemma \ref{parametercompact} gives compactness of the joint
extremal set over $K$. The projections $\Pi_{T_v}$ and the
operators representing $q_v$ vary continuously in operator norm.
Since $K\cap\mathcal E=\varnothing$, compactness gives
\[
 \inf_{(\beta,v)}\inf_{h\in T_v,\ \|h\|_H=1}q_v(h,h)>0,
 \qquad \inf_{(\beta,v)}\beta\|v\|_2^2>0.
\]
Taylor's formula on the sphere and the amplitude estimate in Theorem
\ref{local} yield $\delta_\beta(u)\geq c d_\beta(u)^2$ for
$d_\beta(u)<r$, with $r,c>0$ uniform on $K$.
Suppose $\beta_j\to\beta_0\in K$, $d_{\beta_j}(u_j)\ge r$ and
$\delta_{\beta_j}(u_j)\to0$. Lemma \ref{parametercompact} gives
$\delta_{\beta_0}(u_j)\to0$. By Lemma \ref{nonvanishing}, a subsequence
converges to $v_0\in\mathcal M_{\beta_0}$ in $H$. Theorem
\ref{finitebranches} continues $v_0$ to a maximizing branch $v(\beta)$
near $\beta_0$. Thus
\[
 r\le d_{\beta_j}(u_j)\le\|u_j-v(\beta_j)\|_H\to0 .
\]
This contradiction gives a uniform positive lower bound for the
deficit when $d_\beta(u)\ge r$. Now use $d_\beta\le2$.
\end{proof}

\begin{proposition}[Loss of maximality along a stationary branch]
\label{branchswitch}
Let $0<\beta_0<\beta_m$ and write
\[
 \mathcal M_{\beta_0}=\{\pm v_{1,0},\ldots,\pm v_{N,0}\},
\]
where the positive extremals $v_{i,0}$ are distinct and have trivial
constrained kernels. Let $v_i(\beta)$ denote their local analytic
stationary branches of unit norm. Fix $\varepsilon\in\{-1,1\}$
and put $\beta=\beta_0+\varepsilon t$.
For all sufficiently small $t>0$ there is a fixed nonempty
index set $I$ such that
\[
 \mathcal M_\beta=\{\pm v_j(\beta):j\in I\}.
\]
Suppose $I\ne\{1,\ldots,N\}$. For $i\notin I$, set
\[
 \begin{split}
 \Delta_i(t)&=S_\beta-J_\beta(v_i(\beta)),\\
 d_i(t)&=\operatorname{dist}_H
       (v_i(\beta),\{\pm v_j(\beta):j\in I\}),\\
 d_i(0)&=\operatorname{dist}_H
       (v_{i,0},\{\pm v_{j,0}:j\in I\})>0.
 \end{split}
\]

Set $b(t)=\min_{i\notin I}\Delta_i(t)/d_i(t)^2$. Then
$C_{\mathrm{BE}}(\beta_0)>0$. There are $c>0$ and $t_0>0$ such that
\[
 \frac{b(t)}{1+b(t)/c}\leq C_{\mathrm{BE}}(\beta_0+\varepsilon t)
 \leq b(t)\qquad(0<t<t_0).
\]
In particular
$C_{\mathrm{BE}}(\beta_0+\varepsilon t)=b(t)+O(b(t)^2)$.

For each $i\notin I$ the value gap satisfies
\[
 \Delta_i(t)=a_it^{r_i}+O(t^{r_i+1}),\qquad
 a_i>0,\quad r_i\geq1.
\]
Consequently, with $R=\max_{i\notin I}r_i$,
\[
 C_{\mathrm{BE}}(\beta_0+\varepsilon t)
 \sim t^R\min_{\substack{i\notin I\\r_i=R}}
                  \frac{a_i}{d_i(0)^2}.
\]
\end{proposition}
\begin{proof}
By Theorem \ref{finitebranches} the maximizing index set $I$ is fixed on
the chosen side. Thus each $\Delta_i$ for $i\notin I$ extends analytically
to $t=0$, with $\Delta_i(0)=0<\Delta_i(t)$ for $t>0$. Its first
nonzero Taylor term is $a_i t^{r_i}$, $a_i>0$. Since $d_i(t)\to d_i(0)>0$,
$b(t)\to0$. Testing at each $v_i(\beta)$, $i\notin I$, gives $C_{\mathrm{BE}}(\beta)\leq b(t)$.

There exist $r_0,c>0$ such that for $x=\pm v_i(\beta)$,
\begin{equation}\label{switchlocalestimate}
 J_\beta(x)-J_\beta(u)\geq c\|u-x\|_H^2
 \qquad(\|u\|_H\leq1,\ \|u-x\|_H<r_0).
\end{equation}
Indeed, at the finitely many $\pm v_{i,0}$ the constrained Hessians of
$-J_{\beta_0}$ are coercive. Continuity and Taylor's formula give a
uniform quadratic lower bound on the sphere near every $x$. For
$u=s y$ with $\|y\|_H=1$ near $x$,
\[
 J_\beta(y)-J_\beta(sy)\geq\beta(1-s^2)\|y\|_2^2
 \geq c_1(1-s),\qquad
 \|u-x\|_H\leq \|y-x\|_H+1-s .
\]
This proves \eqref{switchlocalestimate} after reducing $r_0$.

Put $Q_\beta(u)=\delta_\beta(u)/d_\beta(u)^2$ for $d_\beta(u)>0$.
Let $t_j\downarrow0$ and $\beta_j=\beta_0+\varepsilon t_j$.
If $Q_{\beta_j}(u_j)\to0$, then
$\delta_{\beta_j}(u_j)\leq4Q_{\beta_j}(u_j)\to0$.
By the subcritical compactness argument in Lemma \ref{parametercompact},
after extraction $u_j\to\pm v_{i,0}$ in $H$. Hence
$\|u_j\mp v_i(\beta_j)\|_H\to0$.
It follows that $Q_\beta$ is uniformly positive outside the union of
the $r_0$-balls. On each ball centered at a maximizing branch,
\eqref{switchlocalestimate} gives $Q_\beta\geq c$.

Near $x=\pm v_i(\beta)$, $i\notin I$, put $r=\|u-x\|_H$.
By the triangle inequality $d_\beta(u)\leq d_i(t)+r$.
Write $\Delta=\Delta_i(t)$ and $d=d_i(t)$. Cauchy's inequality gives
\[
 (d+r)^2\leq (d^2/\Delta+1/c)(\Delta+cr^2).
\]
By \eqref{switchlocalestimate},
\[
 Q_\beta(u)\geq\frac{\Delta+cr^2}{(d+r)^2}
 \geq\frac{\Delta/d^2}{1+(\Delta/d^2)/c}
 \geq\frac{b(t)}{1+b(t)/c}.
\]
Since $b(t)\to0$, the same bound holds wherever $d_\beta(u)>0$ for small $t$. Thus
$0\leq b(t)-C_{\mathrm{BE}}(\beta)\leq b(t)^2/(c+b(t))$.
Taking the minimum over the finite set of Taylor expansions gives the
stated leading coefficient. At $t=0$, Proposition \ref{global} and
nondegeneracy give $C_{\mathrm{BE}}(\beta_0)>0$.
\end{proof}

\begin{remark}[Two competing branches and convexity]
Suppose $\mathcal M_{\beta_0}=\{\pm v_0,\pm w_0\}$ with distinct positive nondegenerate extremals, and
$J_\beta(v_\beta)-J_\beta(w_\beta)=a h^r+O(|h|^{r+1})$ for $h=\beta-\beta_0$, $a\ne0$. With $d_0=\min_\pm\|v_0\mp w_0\|_H>0$, Proposition \ref{branchswitch} yields
\[
 C_{\mathrm{BE}}(\beta)=\frac{|a|}{d_0^2}|h|^r+O(|h|^{r+1})
 \qquad (h\to0,\ h\ne0).
\]
The maximizing branch changes sides exactly when $r$ is odd. Distinct multipliers give $r=1$ and $a=\mu_{v_0}^{-1}-\mu_{w_0}^{-1}$.

Along any nondegenerate local maximizing branch, put $G(\beta)=J_\beta(v_\beta)$. Differentiating the Euler equation and testing against $h\in T_{v_\beta}$ gives
\[
 q_{v_\beta}(\partial_\beta v_\beta,h)
 =\mu_{v_\beta}\int_Bv_\beta^3e^{\beta v_\beta^2}h,
\]
and hence
\[
 G''(\beta)=\int_Bv_\beta^4e^{\beta v_\beta^2}
 +\frac{2\beta}{\mu_{v_\beta}}
 q_{v_\beta}(\partial_\beta v_\beta,\partial_\beta v_\beta)>0.
\]
Suppose every extremal at $\beta_0$ is nondegenerate and its
branch remains maximizing on the same one-sided interval.
After shrinking that interval, the proof of Proposition
\ref{uniformawaybranches} gives a uniform quadratic bound up to $\beta_0$.
\end{remark}

Whether a maximizing branch can change on a single ball remains open.
For two disjoint balls we can change the maximizing component by
varying one volume at fixed $\beta$.
Write $C_{\mathrm{BE}}(\Omega,\beta)$ for the quadratic constant on $\Omega$.

\begin{proposition}[Two disjoint balls]\label{twoballconstant}\label{sectwoballs}
Let $0<\beta\le\beta_m$ and assume that every extremal on $B$
is constrained nondegenerate. Put $A=S_\beta-|B|$ and let
$\Omega_\tau=B_{(1+\tau)^{1/(2m)}}(a)\cup B_1(b)$ with $|a-b|>3$ and $|\tau|<1/2$. For the maximum and the best quadratic constant on $\Omega_\tau$ we have
\[
 S_{\beta,\tau}=(2+\tau)|B|+\max\{1+\tau,1\}A,\qquad
 C_{\mathrm{eq}}:=C_{\mathrm{BE}}(\Omega_0,\beta)>0.
\]
Each extremal is a rescaled copy of a single-ball extremal supported on a component of largest volume. Moreover,
\begin{equation}\label{exacttwoballconstant}
 C_{\mathrm{BE}}(\Omega_\tau,\beta)=\frac{A}{2}|\tau|
 \quad\text{if}\quad 0<A|\tau|\leq\min\{1,1+\tau\}C_{\mathrm{eq}} .
\end{equation}
\end{proposition}
\begin{proof}
By scaling, $H_0^m(\Omega_\tau)$ is isometric to $H\oplus H$.
Order the volume factors as $a_1\ge a_2$, where
$\{a_1,a_2\}=\{1+\tau,1\}$. Write $g(u)=J_\beta(u)-|B|$ on the unit ball.
In the rescaled coordinates,
\[
 \int_{\Omega_\tau}(e^{\beta u^2}-1)\,dx=a_1g(u_1)+a_2g(u_2),\qquad
 t_i=\|u_i\|_H^2,\quad t_1+t_2\le1.
\]
Testing with $\phi_1$ gives $D:=A-\beta/\lambda_1>0$. For $0\le t\le1$ and $s\ge0$, the exponential series gives $e^{ts}-1\le t^2(e^s-1)+t(1-t)s$. Apply this to $u=\sqrt t\,w$, $\|w\|_H=1$, $s=\beta w^2$, to obtain
\begin{equation}\label{twoballenergybound}
 0\le g(u)\le At-Dt(1-t),\qquad t=\|u\|_H^2 .
\end{equation}
Thus $a_1g(u_1)+a_2g(u_2)\le a_1A$. Equality requires $t_1+t_2=1$, $t_i\in\{0,1\}$ and an extremal on a largest component.

Write $d_i^2=d_\beta(u_i)^2+t_{3-i}$ and $\delta_0=A-g(u_1)-g(u_2)$. For equal weights assume $t_2\le t_1$. By \eqref{twoballenergybound},
\[
 \delta_0\ge D(1-t_1^2-t_2^2)\ge Dt_2,\qquad
 C_{\mathrm{BE}}(\beta)(d_1^2-t_2)\le\delta_0+At_2 .
\]
Here $t_1^2+t_2^2\le t_1(t_1+t_2)\le 1-t_2$.
Theorem \ref{mainstability} gives $C_{\mathrm{BE}}(\beta)>0$. Thus
\[
 \min_i d_i^2\le d_1^2\le
 \left(\frac1D+\frac{1+A/D}{C_{\mathrm{BE}}(\beta)}\right)\delta_0,
\]
which proves $C_{\mathrm{eq}}>0$.

For $\eta=a_1-a_2=|\tau|>0$ the distance is $d_1$ and the deficit is
$\delta=a_2\delta_0+\eta(A-g(u_1))$. Suppose $\eta A\le a_2 C_{\mathrm{eq}}$. If $d_1\le d_2$, then $\delta\ge a_2C_{\mathrm{eq}}d_1^2$. If $d_2<d_1$, use $d_2^2\ge t_1$ and $d_1^2\le1+t_1+t_2\le2$ by sign symmetry. We get
\[
 \delta\ge a_2C_{\mathrm{eq}}t_1+\eta A(1-t_1)
 \ge\eta A\ge\tfrac12\eta A d_1^2.
\]
The pair $(0,v)$, $v\in\mathcal M_\beta$, has $\delta=\eta A$ and $d_1^2=2$, proving \eqref{exacttwoballconstant}.
\end{proof}

\section{Concentration and profiles at the critical exponent}\label{secendpoint}
\subsection{The radial concentration level}\label{secgeneralradial}

Let $B=B^{2m}$ and $m\geq2$. For radial $u\in H_0^m(B)$ set
\[
 s=-2m\log r,\qquad z(s)=\sqrt{\beta_m}\,u(e^{-s/(2m)}).
\]
Define a bilinear form on an interval $I$ by
\[
 Q_I(v,w)=\sum_{j=0}^{m-1}c_j\int_I v^{(j)}w^{(j)},\qquad
 \sum_{j=0}^{m-1}c_j X^j=\prod_{\ell=1}^{m-1}
             \left(1+\frac{m^2}{\ell^2}X\right).
\]
Write $Q_I(w)=Q_I(w,w)$ and use $+$ for $(0,\infty)$.
With $D$ denoting differentiation in the variable of integration, set
\[
 \mathcal L=\prod_{\ell=1}^{m-1}\left(1-\frac{m^2}{\ell^2}D^2\right),
 \qquad f(s)=1-(1-e^{-s/m})^{m-1},\qquad
 d=\int_0^\infty f(s)\,ds=mH_{m-1}.
\]
The last identity follows by integrating $(1-x^{m-1})/(1-x)$
over $(0,1)$ with $x=1-e^{-s/m}$.

\begin{lemma}[The Dirichlet traces in logarithmic coordinates]\label{allradialenergy}
The map $u\mapsto z'$ is an isometry from the radial subspace onto
$H_0^{m-1}(0,\infty)$ with squared norm $Q_+$. Moreover,
\[
 z(0)=0,\qquad \|u\|_H^2=Q_+(z'),\qquad
 \frac{J_{\beta_m}(u)}{|B|}=\int_0^\infty e^{z(s)^2-s}\,ds .
\]
For every such $z$,
\begin{equation}\label{allclamped}
 Q_+(f,z')=0,\qquad Q_+(f)=d .
\end{equation}
\end{lemma}
\begin{proof}
For $\tau=\log r$, the radial Laplacian is
$r^{-2}\partial_\tau(\partial_\tau+2m-2)$.
Since $\partial_\tau r^{-2j}=r^{-2j}(\partial_\tau-2j)$ as operators,
\[
 \begin{aligned}
 r^{2m}P
 &=(-1)^m\prod_{j=0}^{m-1}
   (\partial_\tau-2j)(\partial_\tau+2m-2-2j)\\
 &=(-\partial_\tau^2)\prod_{\ell=1}^{m-1}
           (4\ell^2-\partial_\tau^2).
 \end{aligned}
\]
For smooth radial $u$ compactly supported in $B$, $z$ vanishes near zero.
At infinity $z$ is bounded and its positive-order derivatives
are $O(e^{-s/m})$. Integration by parts in $\int_B uPu$ gives
\[
 \|u\|_H^2=
 \frac{|S^{2m-1}|(2m)4^{m-1}((m-1)!)^2}{\beta_m}Q_+(z')
 =Q_+(z').
\]
The last equality uses $\beta_m=2^{2m}m!\pi^m$.
All $c_j$ are positive. Averaging $C_c^\infty(B)$ approximants
over rotations preserves convergence in $H$. The corresponding
derivatives converge in $H_0^{m-1}(0,\infty)$.
Their primitives converge locally uniformly, since
$|\int_0^s w|\le\sqrt s\,\|w\|_2$.
Thus $z'\in H_0^{m-1}(0,\infty)$ and $z(s)=\int_0^s z'(x)\,dx$.

Conversely, the primitive of any
$w\in C_c^\infty(0,\infty)$ is zero near zero and constant near
infinity. It gives a smooth radial function compactly supported in $B$.
Density proves surjectivity. Polar integration gives the exponential identity.

The function $f$ is a linear combination of $e^{-\ell s/m}$,
$1\leq\ell<m$. Hence $\mathcal L f=0$. Testing first against compactly
supported functions and then using density gives $Q_+(f,z')=0$.
The derivatives of $f-1$ through order $m-2$ vanish at zero.
Integrate $(f-1)\mathcal L f$ over $(0,R)$ and let $R\to\infty$.
The boundary terms at $R$ tend to zero by exponential decay.
This gives $Q_+(f)-\int_0^\infty f=0$.
\end{proof}

Set
\[
 \phi_0(t)=t-m\log(1+e^{t/m}),\qquad
 Z=\int_{\mathbb R}e^{2\phi_0-t}\,dt
   =m\,\mathrm B(m,m)=\frac{2}{\binom{2m}{m}},\quad
 d\nu=Z^{-1}e^{2\phi_0-t}\,dt ,
\]
where $\mathrm B$ is the beta function. Put
\[
 \begin{aligned}
 I(\phi)&=\lim_{T\to\infty}\bigl(Q_{(-T,\infty)}(\phi')-T\bigr),\\
 \mathcal D(g)&=\tfrac14 Q_{\mathbb R}(g')+\int g\,d\nu-\log\int e^g\,d\nu
 \end{aligned}
\]
whenever the expressions are finite.

\begin{lemma}[The exponential integral on the line]\label{allline}
Let $\phi\in H^m_{\mathrm{loc}}(\mathbb R)$ satisfy
$\phi(t)-t\to C$ as $t\to-\infty$. Suppose $g=2(\phi-\phi_0)$
satisfies $g'\in H^{m-1}(\mathbb R)$. Then $I(\phi)$ is finite,
$I_0=I(\phi_0)=-m(H_{2m-1}-H_{m-1})$, and
\begin{equation}\label{allcoreidentity}
 I(\phi)+2C-I_0+\log Z-\log\int_{\mathbb R} e^{2\phi-t}\,dt
 =\mathcal D(g)\geq0 .
\end{equation}
\end{lemma}
\begin{proof}
Let $y=e^{t/m}$ and $F_j=y^j/(1+y)^{2j}$. Then
$e^{2\phi_0-t}=F_m$ and $dt=m\,dy/y$, which gives $Z$.
Differentiation yields
\[
 -\phi_0''=F_1/m,\qquad
 \left(1-\frac{m^2}{j^2}D^2\right)F_j
   =\frac{2(2j+1)}{j}F_{j+1}.
\]
Since $m^{-1}\prod_{j=1}^{m-1}(2(2j+1)/j)=1/Z$, we get
$-D^2\mathcal L\phi_0=F_m/Z$.
At $-\infty$ the difference $\phi_0(t)-t$ and its derivatives
are $O(e^{t/m})$. At $+\infty$ the same holds for $\phi_0$ and its
derivatives with $e^{-t/m}$ in place of $e^{t/m}$.
Integration by parts gives
\[
 Q_{(-T,\infty)}(\phi_0')=T+\int_{\mathbb R}\phi_0\,d\nu+o(1).
\]
Only $-\phi_0(-T)\phi_0'(-T)=T+o(1)$ contributes at the left endpoint.
The change $x=y/(1+y)$ gives $\phi_0=m\log x$ and
$d\nu=x^{m-1}(1-x)^{m-1}dx/\mathrm B(m,m)$.
Differentiating $\mathrm B(b,m)=(m-1)!/\prod_{j=0}^{m-1}(b+j)$ at
$b=m$ gives $I_0=\int\phi_0\,d\nu=-m\sum_{j=m}^{2m-1}1/j$.

For $t>R>0$ we have
\[
 |g(\pm t)|\leq |g(\pm R)|+\sqrt{t-R}\,\|g'\|_{L^2(\{|s|>R\})}.
\]
Consequently $g(t)=o(\sqrt{|t|})$ at both ends.
Also $g^{(k)}\in H^1(\mathbb R)$ for $1\leq k<m$.
In the integration by parts for $Q_{(-T,\infty)}(\phi_0',g')$,
the only nonvanishing boundary contribution in the limit is
$-\phi_0'(-T)g(-T)\to-2C$. Expanding $\phi'=\phi_0'+g'/2$ gives
\[
 \begin{aligned}
 I(\phi)-I_0
 &=\tfrac14Q_{\mathbb R}(g')+
    \lim_{T\to\infty}Q_{(-T,\infty)}(\phi_0',g')\\
 &=\tfrac14Q_{\mathbb R}(g')+\int g\,d\nu-2C .
 \end{aligned}
\]
This proves the identity in \eqref{allcoreidentity}.

For $g\in C_c^\infty(\mathbb R)$ write
$G(x)=g(2m\log|x|)$ on $\mathbb R^{2m}$ and let $\widetilde g$ be
its representative on $S^{2m}$ by stereographic projection.
The probability measure $d\sigma=dV/|S^{2m}|$ induces $d\nu$
in the variable $t=2m\log|x|$, since
$dV=(2/(1+|x|^2))^{2m}dx$.
For the critical conformal operator $P_{2m}^{S}$ on $S^{2m}$,
conformal covariance and the radial factorization above give
\[
 \int_{S^{2m}}\widetilde g P_{2m}^{S}\widetilde g\,dV
 =\int_{\mathbb R^{2m}}G(-\Delta)^mG\,dx
 =\beta_m Q_{\mathbb R}(g').
\]
Beckner's inequality \cite{Beckner} gives
\[
 \log\int e^g\,d\nu-\int g\,d\nu
 \leq\frac{1}{2(2m)!}\int_{S^{2m}}\widetilde g P_{2m}^{S}\widetilde g\,d\sigma
 =\tfrac14Q_{\mathbb R}(g').
\]

For general $g$ choose a smooth cutoff $0\leq\chi\leq1$ equal to one
on $[-1,1]$ and zero outside $[-2,2]$. Set $g_R(t)=\chi(t/R)g(t)$.
Smooth compactly supported mollifications of $g_R$ converge in $H^m$
and uniformly. Thus the inequality and the form identity hold for $g_R$.
For $1\leq k\leq m$ the product rule gives
\[
 \|(g_R-g)^{(k)}\|_2\leq C_m\sum_{j=1}^k
 \|g^{(j)}\|_{L^2(\{|t|>R\})}
 +C_m R^{1/2-k}\sup_{R\leq|t|\leq2R}|g(t)|=o(1).
\]
On spherical harmonics of degree $\ell$ the eigenvalue of $P_{2m}^S$
is $\prod_{j=0}^{2m-1}(\ell+j)$ \cite{Beckner}. Its quadratic form
plus the squared $L^2$ norm is equivalent to the squared $H^m$ norm.
Thus $\widetilde g$ belongs to $H^m(S^{2m})$ by the quadratic form
identity and convergence in $L^2(d\nu)$. Since
$d\nu/dt\leq Z^{-1}e^{-|t|}$, dominated convergence applies
to both $g_R$ and $e^{g_R}$. This proves \eqref{allcoreidentity}.

The spherical inequality and the form identity hold for every
$g$ with $g'\in H^{m-1}(\mathbb R)$. The left asymptote was used
only to evaluate $I(\phi)$.
\end{proof}

\begin{proposition}[Sharp radial concentration and strict comparison]\label{allradiallevel}
For every $m\geq2$,
\[
 \frac{C_{0,\mathrm{rad}}}{|B|}
 =1+Ze^{-I_0-d}
 =1+\frac{2}{\binom{2m}{m}}
       \exp\!\bigl(m(H_{2m-1}-2H_{m-1})\bigr)
 <\frac{S_{\beta_m}}{|B|}.
\]
There are radial $u_L\in X$ with $\|u_L\|_H=1$ and
$u_L\rightharpoonup0$ in $H$ such that, for all sufficiently large $L$,
\[
 J_{\beta_m}(u_L)\geq C_{0,\mathrm{rad}}+c_m|B|/L
\]
with $c_m>0$ independent of $L$.
\end{proposition}
\begin{proof}
\textit{Upper bound at a crossing.}
Suppose $E=Q_+(z')\leq1$ and $A=z(a)$ satisfies
$A^2=a-M$, where $M=2\log a$ and $a$ is large. Then
\[
 \int_a^\infty |z'|^2\leq 1-\frac{A^2}{a}=\frac Ma,\qquad
 |z(a+t)-A|^2\leq Mt/a\quad(t\geq0).
\]
Put $s=a+t$ and define
\begin{equation}\label{allcoreextension}
 \phi(t)=
 \begin{cases}
 s-A^2-d,&s<0,\\
 A z(s)-A^2-\int_s^\infty f(x)\,dx,&s\geq0 .
 \end{cases}
 \qquad g=2(\phi-\phi_0).
\end{equation}
The traces through order $m-1$ agree at $s=0$, since
$z^{(k)}(0)=0$ for $k<m$ and $f-1$ vanishes to order $m-1$.
Thus $\phi\in H^m_{\mathrm{loc}}(\mathbb R)$ and
$\phi'-\phi_0'\in H^{m-1}(\mathbb R)$. In Lemma \ref{allline},
\[
 C=a-A^2-d,\qquad
 I(\phi)=Q_+(A z'+f)-a=A^2E+d-a
\]
by \eqref{allclamped}. In fact, when $T>a$,
$Q_{(-T,\infty)}(\phi')=T-a+Q_+(Az'+f)$.
On $0\leq t\leq32M$ we have
\[
 \begin{aligned}
 z(a+t)^2-a-t
 &= A^2-a+2\phi(t)-t+(z(a+t)-A)^2+2\int_{a+t}^\infty f(x)\,dx\\
 &\leq A^2-a+2\phi(t)-t+O_m(M^2/a).
 \end{aligned}
\]
For $t\geq32M$ use $|z(a+t)|\le |A|+\sqrt{Mt/a}$.
Since $2\sqrt{M/t}\le1/\sqrt8$, for large $a$ we obtain
\[
 z(a+t)^2-a-t\leq -M+2\sqrt{Mt}-(1-M/a)t\leq-t/2 .
\]
Integrate the first bound over $[0,32M]$ and the second over
$[32M,\infty)$. By \eqref{allcoreidentity},
\begin{equation}\label{allcrossingestimate}
 \int_a^\infty e^{z^2-s}\,ds
 \leq Ze^{-I_0-d}\exp\!\left(-A^2(1-E)-\mathcal D(g)+C_m M^2/a\right)
 +2e^{-16M}.
\end{equation}
Indeed $A^2-a+I(\phi)+2C=-d-A^2(1-E)$.

Let $u_j\in X$ be radial and weakly null.
Point evaluation of $z_j$ at each finite $s$ is continuous in the energy
norm. Since $|z_j(s)-z_j(t)|\le\sqrt{|s-t|}$, we have $z_j\to0$
locally uniformly. Set
\[
 a_j=\inf\{s\ge4:z_j(s)^2\ge s-2\log s\},
\]
with $a_j=\infty$ if the set is empty.
Since $s-2\log s>0$ on $[4,\infty)$, we have $a_j\to\infty$.
For large $j$, each finite $a_j$ is a crossing.
On $0\le s\le4$ we have $z_j(s)^2\le s$.
On $4\le s<a_j$ we have $e^{z_j^2-s}\le s^{-2}$.
Dominated convergence gives
\[
 \int_0^{a_j}e^{z_j^2-s}\,ds\longrightarrow1 .
\]
The remaining integral is zero if $a_j=\infty$.
Otherwise \eqref{allcrossingestimate} applies. This proves
$C_{0,\mathrm{rad}}/|B|\le1+Ze^{-I_0-d}$.

\medskip\noindent\textit{A test above the concentration level.}
Let $L>2$ and put
\[
 b_L(s)=\phi_0(s-L)-\phi_0(-L)-\int_0^s f(x)\,dx.
\]
Here $b_L(0)=0$ and $b_L^{(k)}(0)=O_m(e^{-L/m})$ for $1\leq k<m$.
Fix a smooth cutoff $\eta$ equal to one near zero and vanishing
for $s\geq1$. Set
\[
 g_L(s)=-\eta(s)\sum_{k=0}^{m-1}\frac{b_L^{(k)}(0)}{k!}s^k,
 \qquad y_L=b_L+g_L .
\]
Then $\|g_L\|_{C^m}=O_m(e^{-L/m})$, $y_L(0)=0$ and
$y_L'\in H_0^{m-1}(0,\infty)$. By \eqref{allclamped},
\begin{equation}\label{trialradialenergy}
 \begin{aligned}
 E_L:=Q_+(y_L')&=Q_+(y_L'+f)-d
              =Q_+(\phi_0'(\cdot-L)+g_L')-d\\
              &=Q_{(-L,\infty)}(\phi_0')-d+O_m(e^{-L/m})
               = L+I_0-d+O_m(e^{-L/m}).
 \end{aligned}
\end{equation}
The cross term with $g_L'$ is supported in $[0,1]$, where
$\phi_0'(\cdot-L)$ is uniformly bounded in $C^{m-1}$.
The last error follows by integrating the $O_m(e^{t/m})$ difference
between the energy density of $\phi_0$ and one on $(-\infty,-L)$.

Let $z_L=y_L/\sqrt{E_L}$ and let $u_L$ be the corresponding radial
function. It has unit norm. Since $z_L\to0$ locally uniformly,
every weak limit is zero by continuity of point evaluations in $s$.
For $|t|\le L/2$, $g_L(L+t)=0$ and
$\int_{L+t}^\infty f(x)\,dx=O_m(e^{-L/(2m)})$.
Since $\phi_0(-L)=-L+O_m(e^{-L/m})$,
\begin{equation}\label{trialradialcore}
 y_L(L+t)=L+\phi_0(t)-d+O_m(e^{-L/(2m)})\qquad(|t|\le L/2).
\end{equation}
Writing $D_L=L+I_0-d$, we get
\[
 z_L(L+t)^2-L-t
 =2\phi_0(t)-t-I_0-d
     +\frac{(\phi_0(t)-I_0)^2}{D_L}+O_m(e^{-L/(2m)}).
\]
Indeed $|\phi_0(t)|=O_m(L)$ on this interval and $D_L\sim L$.
The density $e^{2\phi_0-t}$ is bounded by $e^{-|t|}$. Its mass
outside $[-L/2,L/2]$ is at most $2e^{-L/2}$. Moreover,
\[
 K_m=\int_{-1}^1 (\phi_0-I_0)^2 e^{2\phi_0-t}\,dt>0 .
\]
Using $e^x\geq1+x$ for the square term on $[-1,1]$ and
$e^{z_L^2}\geq1$ on $[0,L/2]$ yields
\[
 \begin{aligned}
 \frac{J_{\beta_m}(u_L)}{|B|}
 &\geq 1-e^{-L/2}
  +e^{-I_0-d-C_m e^{-L/(2m)}}
       \left(Z-2e^{-L/2}+\frac{K_m}{D_L}\right)\\
 &\geq 1+Ze^{-I_0-d}+\frac{c_m}{L}
 \end{aligned}
\]
for some $c_m>0$ and all sufficiently large $L$.
Letting $L\to\infty$ gives the reverse bound for $C_{0,\mathrm{rad}}$.
Fixing one such $L$ gives the strict inequality with $S_{\beta_m}$.
\end{proof}

\begin{remark}[Prescribed smooth profiles]\label{fixedcoreconcentration}
Let $\phi$ be smooth, with $\phi(t)=t$ for $t\le-R$ and $\phi(t)=c$
for $t\ge R$. For $L>R$ take
\[
 y_L(s)=L+\phi(s-L)-\int_0^s f(x)\,dx,\qquad
 z_L=\frac{y_L}{\sqrt{L+I(\phi)-d}} .
\]
Since $y_L'=1-f$ near zero, $y_L^{(j)}(0)=0$ for $0\le j<m$. By \eqref{allclamped},
$Q_+(y_L')=Q_{(-L,\infty)}(\phi')-d=L+I(\phi)-d$.
Take $L$ large enough that this quantity is positive.
The associated radial functions have unit norm and converge weakly to
zero. Their limiting Adams integral divided by $|B|$ is
\[
 1+e^{-I(\phi)-d}\int_{\mathbb R}e^{2\phi(t)-t}\,dt
 \le 1+Ze^{-I_0-d}.
\]
Indeed $0\le y_L(s)\le s$ on $[0,L/2]$ for large $L$, and there the
integrand is bounded by $e^{-s/3}$. On $s=L+t\ge L/2$ the exponent equals
\[
 2\phi(t)-t-I(\phi)-d+
 \frac{(\phi(t)-I(\phi))^2}{L+I(\phi)-d}+O_\phi(e^{-L/(2m)}).
\]
It is at most $C_\phi-|t|/3$ since $\phi(t)=t$ on $[-L/2,-R]$
and $\phi(t)=c$ for $t\ge R$. Dominated convergence gives the limit.
Cutting off $\phi_0(t)-t$ on the far left and $\phi_0(t)$ on the far right
over intervals of length one gives smooth profiles approaching equality.
All derivative errors decay exponentially. The integral converges by
the same exponential tails.
\end{remark}

\subsection{Reduction to radial sequences}\label{secfullcritical}

\begin{proposition}[Radial reduction of the concentration level]\label{concentrationreduction}
On the unit ball $B\subset\mathbb R^{2m}$, $m\ge2$, one has
$C_0=C_{0,\mathrm{rad}}$. There are smooth positive radial $w_K$
with $\|w_K\|_H=1$, $w_K\rightharpoonup0$ in $H$, and
$J_{\beta_m}(w_K)\to C_0$.
\end{proposition}
\begin{proof}
Put $\beta=\beta_m$. For integers $L>K\geq1$ define
\[
 T_{K,L}(t)=1+\frac{t}{K}+\sum_{j=K+1}^L\frac{t^j}{j!},
 \qquad
 M_{K,L}=\max_{\|u\|_H\le1}\int_B T_{K,L}(\beta u^2).
\]
The embedding $H\hookrightarrow L^{2L}(B)$ is compact.
Thus a maximizer $w$ exists. Strict increase of $T_{K,L}$ gives
$\|w\|_H=1$. The Euler equation reads
\[
 Pw=\mu Ww,\qquad W=T'_{K,L}(\beta w^2),\qquad
 \mu^{-1}=\int_B Ww^2 .
\]
The polynomial $Ww$ belongs to $L^p(B)$ for every finite $p\ge1$.
Dirichlet regularity and iteration give $w\in C^\infty(\overline B)$.
For $\Phi(s)=T_{K,L}(\beta s)$, $\Phi'(s)\ge\beta/K$ and
$\Phi''(s)\ge0$ on $[0,\infty)$. By Proposition \ref{sign} we may
take $w$ positive and radial.

Fix $K$ and put $T_K=\lim_{L\to\infty}T_{K,L}$. If $u_i\in X$
and $u_i\rightharpoonup0$, compactness gives $\|u_i\|_{2j}\to0$
for each fixed $j$. Hence
\[
 0\le J_\beta(u_i)-\int_B T_K(\beta u_i^2)
 =\Bigl(1-\frac1K\Bigr)\beta\|u_i\|_2^2+
    \sum_{j=2}^K\frac{\beta^j}{j!}\|u_i\|_{2j}^{2j}\longrightarrow0.
\]
Take the upper limit along each weakly null sequence.
Monotone convergence for fixed $u$ then gives
\[
 C_0\le\sup_{u\in X}\int_B T_K(\beta u^2)
 =\sup_{u\in X}\sup_{L>K}\int_B T_{K,L}(\beta u^2)
 =\sup_{L>K}M_{K,L}.
\]
Choose $L_K>K$ with $M_{K,L_K}\ge C_0-K^{-1}$ and let $w_K$
be a positive radial maximizer. Proposition \ref{allradiallevel}
gives $C_0\ge C_{0,\mathrm{rad}}>|B|$.

Suppose a subsequence converges weakly to $w\ne0$.
After extraction, $w_K\to w$ almost everywhere.
Since $\|w_K-w\|_H^2\to1-\|w\|_H^2<1$, the nonzero-limit estimate
in the proof of Lemma \ref{nonvanishing} gives
$\sup_K\int_B e^{p\beta w_K^2}<\infty$ on this subsequence for some $p>1$.
This estimate uses only the norm bound and weak convergence to $w\ne0$.
Almost everywhere, $t_K=\beta w_K^2$ remains bounded and hence
\[
 0\le T_{K,L_K}(t_K)-1\le t_K/K+\sum_{j>K}t_K^j/j!\longrightarrow0.
\]
Since $T_{K,L_K}(t_K)\le e^{t_K}$, Vitali's theorem gives
$M_{K,L_K}\to|B|$, contradicting $M_{K,L_K}\ge C_0-K^{-1}$.
Thus $w_K\rightharpoonup0$, and
\[
 C_0\le\liminf_K J_\beta(w_K)\le\limsup_K J_\beta(w_K)
 \le C_{0,\mathrm{rad}}\le C_0.
\]
\end{proof}

\begin{proof}[Proof of Theorem \ref{allballlevel}]
Propositions \ref{allradiallevel} and \ref{concentrationreduction}
give the formula and the strict gap. If $J_{\beta_m}(u_j)\to S_{\beta_m}$
and $u_j\rightharpoonup u$, then $u\ne0$ by the definition of $C_0$.
Lemma \ref{nonvanishing} gives strong convergence. For $m=2$, the formula
reduces to $1+e^{-1/3}/3$. The strict lower bound $S_{32\pi^2}>5|B|/4$
is proved in Proposition \ref{explicitthreshold} below.
\end{proof}

\subsection{Radial profiles at the concentration level}\label{secradialprofiles}

Let $\phi$ satisfy Lemma \ref{allline}. Put
$J(\phi)=\int_{\mathbb R}e^{2\phi(t)-t}\,dt$.
There is a unique $b\in\mathbb R$ such that
\begin{equation}\label{axialcenter}
 \int_{\mathbb R}\tanh\!\left(\frac{t-b}{2m}\right)e^{2\phi(t)-t}\,dt=0 .
\end{equation}
Indeed, the left side decreases continuously from $J(\phi)$ to $-J(\phi)$.
Set
\[
 c=\phi(b)-\phi_0(0),\qquad
 G(t)=2\bigl(\phi(t+b)-c-\phi_0(t)\bigr).
\]

\begin{lemma}[Centering the profile]\label{centeredcore}
For $g=2(\phi-\phi_0)$ we have $\mathcal D(G)=\mathcal D(g)$ and
\[
 Q_{\mathbb R}(G')\le 8\mathcal D(g).
\]
In particular, if $\mathcal D(g_j)\to0$, then
$G_j\to0$ in $H^m_{\mathrm{loc}}(\mathbb R)$ and
$e^{G_j}d\nu/\int e^{G_j}d\nu\to d\nu$ in total variation.
\end{lemma}
\begin{proof}
The exponential decay of the derivatives of $\phi_0'$ gives
$\phi_0'(\cdot+b)-\phi_0'\in H^{m-1}(\mathbb R)$ for every fixed $b$.
Put $\psi(t)=\phi(t+b)-c$. Its left asymptote is $t+C+b-c$,
$I(\psi)=I(\phi)-b$ and $J(\psi)=e^{b-2c}J(\phi)$.
Thus \eqref{allcoreidentity} gives the deficit identity.
In the stereographic coordinates of Lemma \ref{allline} the last
coordinate of $S^{2m}$ is $\tanh(t/(2m))$. All other moments vanish
by axial symmetry. Since
\[
 e^{G(t)}d\nu(t)=Z^{-1}e^{b-2c}e^{2\phi(t+b)-(t+b)}\,dt,
\]
condition \eqref{axialcenter} gives zero center of mass.
By Lemma \ref{allline}, $\widetilde G/(2m)\in H^m(S^{2m})$.
Apply the axial inequality of Gui, Li, Wei and Ye
\cite{GLWY} to this function with $\alpha=1/2$.
With $d\sigma=dV/|S^{2m}|$ this gives
\[
 \log\int e^G\,d\nu-\int G\,d\nu
 \le \frac{1}{4(2m)!}\int_{S^{2m}}\widetilde G P_{2m}^S\widetilde G\,d\sigma
 =\tfrac18 Q_{\mathbb R}(G').
\]
For $m=2$ this also follows from \cite[Theorem 1.1]{LWY}.
Subtracting gives the stated bound. Since $G(0)=0$,
$|G(t)|\le\sqrt{|t|Q_{\mathbb R}(G')}$. In particular,
$\|G\|_{H^m(-R,R)}^2\le C_{m,R}Q_{\mathbb R}(G')$ for $R>0$.
If $\mathcal D(g_j)\to0$, then $e^{G_j}\to1$ in $L^1(d\nu)$
by domination by $e^{C\sqrt{|t|}}$. Normalization preserves this limit.
\end{proof}

\begin{remark}\label{qualitativecenter}
The convergence in Lemma \ref{centeredcore} also follows directly from
Beckner's original inequality and its equality cases \cite{Beckner,CLT}.
Write $q_\pm=Q_{\mathbb R_\pm}(G')$ and $q=q_++q_-$.
Choose $R>0$ with $\tanh(R/(2m))\ge1/2$.
By the vanishing moment, each of $[-R,\infty)$ and $(-\infty,R]$
has at least a third of the normalized mass. On the positive half-line,
$G(t)\le\sqrt{q_+t}$. Completing the square in $\sqrt t$ gives
\[
 \int_0^\infty e^{G(t)-t}\,dt
 \le C(1+\sqrt{q_+})e^{q_+/4}.
\]
Use the corresponding negative half-line estimate and
$|G(t)|\le\sqrt{Rq}$ for $|t|\le R$. Taking the smaller of the two bounds,
\[
 \log\int e^G\,d\nu\le \tfrac18q+C_m(1+\sqrt q),\qquad
 \left|\int G\,d\nu\right|\le C_m\sqrt q .
\]
Thus $q$ is bounded along any sequence with deficit tending to zero.
After extraction $G_j$ converges locally uniformly and $G_j'$ converges
weakly in $H^{m-1}$. The bound $|G_j(t)|\le C\sqrt{|t|}$ passes both
integrals and the moment to the limit. Weak lower semicontinuity gives
equality in Beckner's inequality. The axial equality densities are
proportional to $(1-\tau\omega_{2m+1})^{-2m}$, $|\tau|<1$.
Pairing the two hemispheres shows that the last moment vanishes only
for $\tau=0$. The value at zero fixes the limiting function as zero.
For this subsequence,
\[
 \tfrac14 q_j=\mathcal D(G_j)-\int G_j\,d\nu
                +\log\int e^{G_j}\,d\nu\longrightarrow0 .
\]
Every subsequence admits such a further subsequence.
\end{remark}

\medskip\noindent\textit{A remainder at the first crossing.}
Fix a crossing $a$ as in \eqref{allcoreextension}.
Let $Z_a$ minimize $Q_{(0,a)}(w')$ over
$w\in H^m(0,a)$ with the same traces as $z$ through order $m-1$
at both ends. The trace conditions define a closed affine space.
The prescribed value at zero makes the derivative norm coercive on
differences. The unique minimizer satisfies
\[
 Q_{(0,a)}(z')=Q_{(0,a)}(Z_a')+R_a,\qquad
 R_a=Q_{(0,a)}(z'-Z_a').
\]
Replace $z$ by $Z_a$ on $[0,a]$ and keep $z$ elsewhere.
The resulting profile $z^*$ has energy $E-R_a$ and the same
tail. Use $z^*$ in \eqref{allcoreextension} and denote the resulting
functions by $\phi^*,g^*$. Set
\[
 L_a=\int_{-\infty}^0 e^{2\phi^*-t}\,dt,\qquad
 T_a=\int_0^\infty e^{2\phi^*-t}\,dt,\qquad
 I_a=\int_a^\infty e^{z^2-s}\,ds .
\]
In the proof of \eqref{allcrossingestimate} the integral on
$0\le t\le32M$ is bounded using $T_a$ alone. Retaining
$T_a/J(\phi^*)$ gives
\begin{equation}\label{quantitativecrossing}
 A^2(1-E+R_a)+\mathcal D(g^*)+\log(1+L_a/T_a)
 \le \log\frac{Ze^{-I_0-d}}{I_a}+C_m M^2/a .
\end{equation}
Indeed $I_a\ge M^{-1}e^{-M-3}$ by integration over $0\le t\le 1/M$,
since $2|A||z(a+t)-A|\le2\sqrt{Mt}$.
Set $\delta=2e^{-16M}$. Integration on $[0,32M]$ gives
\[
 I_a-\delta\le Ze^{-I_0-d}
  e^{-A^2(1-E+R_a)-\mathcal D(g^*)+C_m M^2/a}
  \frac{T_a}{L_a+T_a}.
\]
Now $-\log(1-\delta/I_a)=O(Me^{-15M})$, which proves
\eqref{quantitativecrossing}.

Let $b$ center $\phi^*$ as in \eqref{axialcenter}, and let $G$
be its centered function. For $s>0$,
\[
 A(z^*)'(s)+f(s)-\phi_0'(s-a-b)=\tfrac12G'(s-a-b).
\]
The zero extension of $z'-(z^*)'$ from $(0,a)$ has squared norm
$R_a$ in $Q_+$ by the matching traces. Lemma \ref{centeredcore}
and the triangle inequality therefore give
\begin{equation}\label{wholeaxisprofile}
\begin{aligned}
 Q_+\bigl(Az'+f-\phi_0'(\cdot-a-b)\bigr)
 &\le (|A|\sqrt{R_a}+\sqrt{2\mathcal D(g^*)})^2\\
 &\le 3\left(\log\frac{Ze^{-I_0-d}}{I_a}+C_m M^2/a\right),
\end{aligned}
\end{equation}
where the last step uses $(x+\sqrt2\,y)^2\le3(x^2+y^2)$
and \eqref{quantitativecrossing}.

\begin{proof}[Proof of Theorem \ref{mainradialcritical}]
Take the first crossings $a_j$ from the proof of
Proposition \ref{allradiallevel}. The integral up to $a_j$ tends to one.
Since $J_{\beta_m}(u_j)/|B|\to1+Ze^{-I_0-d}$, the $a_j$ are finite
for all large $j$ and $I_{a_j}\to Ze^{-I_0-d}$.
Write $M_j=2\log a_j$ and
\[
 \eta_j=\log\frac{Ze^{-I_0-d}}{I_{a_j}}+C_m M_j^2/a_j
\]
with the constant from \eqref{quantitativecrossing}. Then
$\eta_j\ge0$ and $\eta_j\to0$.
All three nonnegative terms on the left of \eqref{quantitativecrossing}
are bounded by $\eta_j$.
In particular
\[
 a_j(1-\|u_j\|_H^2+R_{a_j})\to0,\qquad
 L_{a_j}/T_{a_j}\to0,\qquad \mathcal D(g^*_j)\to0 .
\]

Center $\phi^*_j$ as in \eqref{axialcenter}, with parameters $b_j,c_j$.
Set $q_j=Q_{\mathbb R}(G_j')$. Lemma \ref{centeredcore} gives
$q_j\le8\eta_j$. For the limits below it suffices that $q_j\to0$,
which also follows from Remark \ref{qualitativecenter}.
Indeed, the matching traces at $a_j$ give
\[
 Q_+\bigl(A_jz_j'+f-\phi_0'(\cdot-a_j-b_j)\bigr)^{1/2}
 \le |A_j|\sqrt{R_{a_j}}+\tfrac12\sqrt{q_j}\to0 .
\]
The equivalence of $Q_+$ with the squared $H^{m-1}$ norm gives the
derivative limit. Under the probability $e^{G_j}d\nu/\int e^{G_j}\,d\nu$,
the mass of $(-\infty,-b_j)$
equals $L_{a_j}/(L_{a_j}+T_{a_j})$. Its limit is zero.
Total variation convergence and positivity of $d\nu/dt$ imply
$b_j\to+\infty$. Since $m\ge2$, the embedding $H^1(\mathbb R)\subset
L^\infty(\mathbb R)$ gives $\|G_j'\|_\infty\to0$. Thus
\[
 A_j z_j'(a_j)+f(a_j)=(\phi_j^*)'(0)
   =\phi_0'(-b_j)+\tfrac12G_j'(-b_j)\to1 .
\]
On each fixed compact interval in $t$ we have $b_j+t>0$ eventually.
There $z^*_j=z_j$ at $s=a_j+b_j+t$, and
\[
 A_j\bigl(z_j(s)-z_j(a_j+b_j)\bigr)
 =\phi_0(t)-\phi_0(0)+\tfrac12 G_j(t)
   -\int_{a_j+b_j}^s f(x)\,dx .
\]
The integral tends to zero locally in $C^m$. Lemma \ref{centeredcore}
gives $G_j\to0$ in $H^m_{\mathrm{loc}}$, proving the local limit.

To locate $b_j$, apply \eqref{allcoreidentity} to $\phi^*_j$.
With $E_j=\|u_j\|_H^2$ we obtain
\[
 \begin{aligned}
 \log J(\phi^*_j)
 &=M_j+\log Z-I_0-d-A_j^2(1-E_j+R_{a_j})-\mathcal D(g_j^*)\\
 &=M_j+\log Z-I_0-d+O(\eta_j).
 \end{aligned}
\]
Since $G_j(0)=0$, $|G_j(t)|\le\sqrt{q_j|t|}$.
Jensen's and Beckner's inequalities yield
\[
 \left|\int G_j\,d\nu\right|\le C_m\sqrt{q_j},\qquad
 0\le\log\int e^{G_j}\,d\nu-\int G_j\,d\nu\le q_j/4 .
\]
By the centering identity,
$\log J(\phi^*_j)=2c_j-b_j+\log Z+O_m(\sqrt{q_j})$.
At $t=-b_j$ the definition of $G_j$ gives
\[
 c_j=b_j+m\log(1+e^{-b_j/m})
     -\int_{a_j}^\infty f(x)\,dx-\tfrac12G_j(-b_j).
\]
Comparing the two expressions for $\log J(\phi^*_j)$ yields
\[
 b_j=M_j-I_0-d+
 O_m\bigl(\eta_j+\sqrt{b_jq_j}+e^{-b_j/m}+e^{-a_j/m}\bigr).
\]
Divide by $b_j\to\infty$ to get $M_j/b_j\to1$.
Now $\sqrt{b_jq_j}=o(\sqrt{M_j})$, so
$b_j=2\log a_j+o(\sqrt{\log a_j})$. The ratio of radii follows
from $r=e^{-s/(2m)}$.
\end{proof}

\subsection{Four-dimensional constants}
\begin{remark}[The four-dimensional concentration level]\label{concentrationliterature}
For $B_R\subset\mathbb R^4$, Chen--Lu--Zhu
\cite[Lemma 3.16 of arXiv:1812.00413v3]{CLZ2020} state that
\[
 \limsup_{j\to\infty}\int_{B_R}
       (e^{\beta_j u_j^2}-1-\alpha u_j^2)
 \leq\frac{|B_R|}{3}e^{-1/3},
 \qquad \beta_j\uparrow32\pi^2,
\]
for weakly null sequences in $H_0^2(B_R)$ with $\|\Delta u_j\|_2=1$.
They invoke \cite[(5.23)]{LY} for subcritical extremals.
For fixed $\alpha$, $\alpha\|u_j\|_2^2\to0$.
By monotone convergence we may choose $\beta_j\uparrow32\pi^2$ such that
\[
 0\le\int_{B_R}\bigl(e^{32\pi^2u_j^2}-e^{\beta_ju_j^2}\bigr)\,dx
 \le 1/j .
\]
If $\|\Delta u_j\|_2\to1$, normalization preserves weak convergence
to zero and increases the exponential. If $\sup_j\|\Delta u_j\|_2<1$,
uniform integrability follows from Adams' inequality.
This gives the upper bound on the whole energy ball by extraction.
For radial sequences \eqref{quantitativecrossing} also controls the
defect and the location of the profile.
\end{remark}
\begin{proposition}[The explicit four-dimensional threshold]
\label{explicitthreshold}
On the unit ball in $\mathbb R^4$,
\[
 C_0/|B|=1+e^{-1/3}/3<5/4<S_{32\pi^2}/|B|.
\]
\end{proposition}
\begin{proof}
The equality follows from Propositions \ref{allradiallevel} and \ref{concentrationreduction} with $m=2$.
For the strict gap, consider the clamped polynomial
\[
 h(r)=(1-r^2)^2(3-2r^2),\qquad u=h/\|\Delta h\|_2 .
\]
Put $y=r^2$. Then $dx=\pi^2y\,dy$ after angular integration, and
\[
 \Delta h=-8(12y^2-21y+8),\qquad
 \|\Delta h\|_2^2=64\pi^2\int_0^1y(12y^2-21y+8)^2\,dy
   =\tfrac{464}{5}\pi^2 .
\]
Thus $32\pi^2u^2=(10/29)h^2$. Write $a_k$ for the $k$-th
Taylor term in $J_{32\pi^2}(u)/|B|$. We have
\[
 a_k=\frac{2(10/29)^k}{k!}\int_0^1y(1-y)^{4k}(3-2y)^{2k}\,dy,
 \qquad a_1=\frac4{29}.
\]
The arithmetic-geometric mean inequality gives
$3-2y=1+2(1-y)\ge3(1-y)^{2/3}$. Hence
\[
 a_k\ge\frac{2(90/29)^k}{k!(16k/3+1)(16k/3+2)}.
\]
For $k=2,3,4$ these bounds exceed $651/10^4$, $325/10^4$ and
$148/10^4$, respectively. Thus
\[
 \frac{J_{32\pi^2}(u)}{|B|}-1
 >\sum_{k=1}^4 a_k>\frac{1379+651+325+148}{10^4}>\frac14 .
\]
Since $e^{1/3}>4/3$, we also have $1+e^{-1/3}/3<5/4$.
\end{proof}

\begin{remark}[Point evaluation and the exterior minimizer]\label{radialtwotrace}
For $m=2$ we have $Q_+(z')=\int_0^\infty (z'^2+4z''^2)$ and the sharp bound
\[
 |z(s)|^2\le (s-3+4e^{-s/2}-e^{-s})Q_+(z').
\]
The factor is the squared dual norm of $w\mapsto\int_0^s w$.
Integrate the Dirichlet kernel $(e^{-|t-r|/2}-e^{-(t+r)/2})/4$
of $1-4D^2$ over $(0,s)^2$.

On $(0,s)$ impose $z(0)=z'(0)=0$,
$z(s)=a$ and $z'(s)=b$. Set $T=\tanh(s/4)$ and $c=(a-2Tb)/(s-4T)$.
The minimizing derivative is
\[
 w(t)=c(1-\cosh(t/2)+T\operatorname{sinh}(t/2))+b\frac{\operatorname{sinh}(t/2)}{\operatorname{sinh}(s/2)}.
\]
It has endpoint values $0,b$, integral $a$ and $w-4w''=c$.
Integration by parts gives orthogonality to all admissible differences
and the minimum
\[
 Q_{(0,s)}(w)=ca+4bw'(s)
 =\frac{(a-2Tb)^2}{s-4T}+2b^2\coth(s/2).
\]
\end{remark}

\begin{remark}[The remaining spectral question]\label{criticalresearch}
On the ball the critical quadratic estimate is equivalent to
$\langle Pv,L_v^{-1}Pv\rangle<0$ at every critical extremal by
Theorem \ref{mainstability} and Proposition \ref{slope}.
The example in Proposition \ref{twoballconstant} concerns variation of
the volumes of two components. We do not know whether a degenerate extremal
exists on a single ball. For symmetry breaking under a H\'enon
weight, see \cite{CT}.
\end{remark}

\section{Sharp concentration levels on smooth bounded domains}\label{secdomains}

Let $n=2m$, $\beta=\beta_m$ and $P=(-\Delta)^m$.
For a smooth bounded open set $U\subset\mathbb R^n$, write $H(U)=H_0^m(U)$
with the energy norm. We identify $H(U)$ with its zero extension
in $H(D)$ whenever $U\subset D$. This is an isometry by density.
For the Dirichlet Green function of $P$ write
\[
 G_U(x,p)=\frac n\beta\log\frac1{|x-p|}+R_U(p)+o(1)
 \qquad (x\to p,\ p\in U).
\]
The sign of $G_U$ will only be used when $U$ is a ball.

\subsection{The height of a concentrating sequence}

Write $B$ for the unit ball. For $x,y\in B$, $x\ne y$, set
$s=(1-2x\cdot y+|x|^2|y|^2)^{1/2}/|x-y|$.
Since $s^2-1=(1-|x|^2)(1-|y|^2)/|x-y|^2$, Boggio's formula
\cite{Boggio,GS} gives
\[
 G_B(x,y)=\frac n\beta\int_1^s(1-t^{-2})^{m-1}\frac{dt}{t}
 =\frac n\beta\left(\log s-\frac12
          \sum_{k=1}^{m-1}\frac{(1-s^{-2})^k}{k}\right).
\]
Thus for $D=B_R(a)$, by critical scaling,
\begin{equation}\label{domainballgreen}
 \beta R_D(p)=n\log\left(R\left(1-\frac{|p-a|^2}{R^2}\right)\right)-d,
 \qquad d=mH_{m-1}.
\end{equation}
Moreover $0\le G_D(x,y)\le(n/\beta)\log(2R/|x-y|)$.
For any measurable $E\subset D$ of positive measure let
$w_E\in H(D)$ solve $Pw_E=\chi_E/|E|$, where $\chi_E$ is the indicator of $E$.
Then
\begin{equation}\label{domainmean}
 0\le w_E(x)=\frac1{|E|}\int_E G_D(x,y)\,dy
 \le\frac1\beta\log\frac1{|E|}+C_D,\qquad
 \|w_E\|_{H(D)}^2=\frac1{|E|}\int_E w_E\,dx .
\end{equation}
Indeed the logarithmic upper bound has largest integral over the ball
of volume $|E|$ centered at $x$. Its average there is
$(n/\beta)(\log(2R/r)+1/n)$ with $r^n=|E|/|B|$.

\begin{lemma}[One concentration point and one height]\label{domainsingleheight}
Suppose $u_j\rightharpoonup0$ in $H(\Omega)$, $\|u_j\|_{H(\Omega)}\le1$ and
\[
 d\xi_j=(e^{\beta u_j^2}-1)\,dx,\qquad \xi_j(\Omega)\to c>0.
\]
Every weak limit of $\xi_j$ on $\overline\Omega$ is $c\delta_p$
for some $p\in\overline\Omega$.
There are real $t_j$ with $|t_j|\to\infty$ and measurable $V_j\subset\Omega$
such that
\[
 |V_j|\to0,\qquad \xi_j(\Omega\setminus V_j)\to0,\qquad
 \|u_j/t_j-1\|_{L^\infty(V_j)}\to0 .
\]
\end{lemma}
\begin{proof}
Fix a ball $D$ containing $\overline\Omega$. On any subsequence
with $\xi_j\rightharpoonup\xi$, extract a further subsequence with
$|D_m u_j|^2dx\rightharpoonup\gamma$ on $\overline\Omega$.
If $\gamma(\{x\})<1$, take $\chi\in C_c^\infty(D)$ equal to one
near $x$ with $\int\chi^2d\gamma<1$. Since $u_j\to0$ in $H^{m-1}(D)$,
\[
 \|\chi u_j\|_{H(D)}^2=\int\chi^2d\gamma+o(1).
\]
Adams' inequality gives a local $L^q$ bound for $e^{\beta u_j^2}$
with some $q>1$. Thus $\xi_j$ tends to zero there by convergence
in measure and uniform integrability. Every point in the support of
$\xi$ must have $\gamma$-mass at least one. Since $\xi(\overline\Omega)=c>0$
and $\gamma(\overline\Omega)\le1$, we have $\xi=c\delta_p$ and
$\gamma=\delta_p$ for a single $p$.

Choose integers $K_j\to\infty$ with $e^{K_j}\|u_j\|_2^2\to0$.
The $\xi_j$-mass of $\{\beta u_j^2<K_j\}$ is at most
$\beta e^{K_j}\|u_j\|_2^2$. For $k\ge K_j$ and $\sigma=\pm1$, set
\[
 E_{k,\sigma}=\{k\le\beta u_j^2<k+1,\ \sigma u_j>0\}.
\]
Let $V_j$ be the union of the sets with $|E_{k,\sigma}|\ge e^{-k}/k^2$.
The other sets have total $\xi_j$-mass at most
$2e\sum_{k\ge K_j}k^{-2}=o(1)$. Also $|V_j|\le\beta\|u_j\|_2^2/K_j$.

For each set $E=E_{k,\sigma}$ in this union write
$e_E=\sigma\sqrt{\beta/k}\,w_E$. In $H(D)$,
\[
 \langle u_j,e_E\rangle=\frac{\sigma}{|E|}\sqrt{\frac\beta k}\int_E u_j\,dx
 \ge1,\qquad
 1\le\|e_E\|^2\le1+C\frac{\log k}{k}
\]
by \eqref{domainmean}. Hence $\|u_j-e_E\|^2\le C(\log k)/k$.
For two such sets $E=E_{k,\sigma}$ and $F=E_{\ell,\tau}$ with $k\le\ell$,
the triangle inequality gives
\[
 \|e_E-e_F\|^2
 \le 2\|e_E-u_j\|^2+2\|e_F-u_j\|^2
 \le C\frac{\log k}{k}.
\]
Since both norms are at least one, polarization and \eqref{domainmean} give
\[
 1-C\frac{\log k}{k}
 \le \langle e_E,e_F\rangle
 =\frac{\sigma\tau\beta}{\sqrt{k\ell}\,|F|}\int_F w_E\,dx
 \le \sqrt{\frac{k}{\ell}}\left(1+C\frac{\log k}{k}\right).
\]
Since $w_E\ge0$ on the enclosing ball, positivity of the inner
product gives $\sigma=\tau$. Squaring the bounds gives
$\ell/k\le 1+C(\log k)/k$ for large $j$. The union has positive measure for large $j$.
Take its smallest index $k_j$, the common sign $\sigma_j$,
and $t_j=\sigma_j\sqrt{k_j/\beta}$. On $V_j$ we have
$1\le u_j/t_j\le(1+C(\log k_j)/k_j)^{1/2}$ almost everywhere.
\end{proof}

\subsection{Comparison of domains}

\begin{lemma}[Orthogonal correction]\label{domaincomparison}
Let $\overline\Omega\subset D$ with $D$ smooth and bounded.
Assume the hypotheses of Lemma \ref{domainsingleheight} and
$\xi_j\rightharpoonup c\delta_p$.
Let $h\in H(D)$ be orthogonal to $H(\Omega)$ and continuous near $p$.
Put $d_h=\|h\|_{H(D)}^2$. There are $v_j\rightharpoonup0$ in $H(D)$
of norm at most one such that for every open neighborhood $W\subset D$ of $p$,
\begin{equation}\label{domainlower}
 \liminf_j\int_W(e^{\beta v_j^2}-1)\,dx
 \ge c\exp\{\beta(2h(p)-d_h)\}.
\end{equation}
\end{lemma}
\begin{proof}
Use $t_j,V_j$ from Lemma \ref{domainsingleheight}. By orthogonality,
\[
 v_j=\frac{u_j+h/t_j}{\sqrt{1+d_h/t_j^2}},\qquad
 \|v_j\|_{H(D)}^2=\frac{\|u_j\|_{H(\Omega)}^2+d_h/t_j^2}{1+d_h/t_j^2}\le1 .
\]
Thus $\|v_j-u_j\|_{H(D)}\to0$. On $V_j$ intersected with any
sufficiently small ball about $p$,
\[
 v_j^2-u_j^2=
 \frac{2h(u_j/t_j)+h^2/t_j^2-d_h(u_j/t_j)^2}{1+d_h/t_j^2}
 =2h-d_h+o(1)
\]
in $L^\infty$ on this intersection. Fix $\varepsilon>0$ and shrink the ball
inside $W$ so that $2h\ge2h(p)-\varepsilon$ there.
Its intersection with $V_j$ has $\xi_j$-mass tending to $c$ and
volume tending to zero. Integrating on this intersection gives
\eqref{domainlower} with $2h(p)$ replaced by $2h(p)-\varepsilon$.
Let $\varepsilon\downarrow0$.
\end{proof}

\begin{lemma}[Difference of regular parts]\label{domainregular}
Let $\Omega\subset D$ be smooth bounded open sets and let $p\in\Omega$.
Extend $G_\Omega(\cdot,p)$ by zero.
Then $h=G_D(\cdot,p)-G_\Omega(\cdot,p)$ belongs to $H(D)$,
is orthogonal to $H(\Omega)$ and is smooth in $\Omega$. Moreover,
\[
 \|h\|_{H(D)}^2=h(p)=R_D(p)-R_\Omega(p).
\]
\end{lemma}
\begin{proof}
Take $\chi\in C_c^\infty(\Omega)$ equal to one near $p$ and set
$S=(n/\beta)\chi\log(1/|x-p|)$. The fundamental solution gives
$PS=\delta_p+f$ with $f\in C_c^\infty(\Omega\setminus\{p\})$
\cite[Section 2]{DM}. For $U=\Omega,D$, write
$G_U(\cdot,p)=S+r_U$, where $r_U\in H(U)$ solves $Pr_U=-f$.
Indeed this sum has the prescribed pole and homogeneous traces.
The cutoff has compact support in $\Omega$.
Zero extension embeds $H(\Omega)$ isometrically in $H(D)$,
even when the boundaries meet. Hence $h=r_D-r_\Omega\in H(D)$
and $Ph=0$ in $\Omega$.
Interior regularity and density give smoothness and orthogonality.
Testing the equation for $r_D$ with $h$ yields
\[
 \|h\|_{H(D)}^2=\langle r_D,h\rangle_{H(D)}=-\int_\Omega fh\,dx.
\]
Since $S$ has compact support in $\Omega$ and $h$ is smooth there,
$0=\langle S,Ph\rangle=\langle PS,h\rangle=h(p)+\int_\Omega fh\,dx$.
Finally $h(p)=R_D(p)-R_\Omega(p)$ by the expansion at the pole.
\end{proof}

\begin{proposition}[Boundary behavior of the regular part]\label{domainboundary}
Let $t=\operatorname{dist}(p,\partial\Omega)$.
There is $r>0$ depending only on $\Omega$ such that, for $0<t<r$,
\[
 2t-t^2/r\le \exp\left(\frac{\beta R_\Omega(p)+d}{n}\right)
 \le 2t+t^2/r,\qquad d=mH_{m-1}.
\]
In particular $R_\Omega$ attains its maximum in the interior.
\end{proposition}
\begin{proof}
Lemma \ref{domainregular} gives $R_\Omega(p)\le R_D(p)$ under inclusion.
For the regular remainder in that lemma write $r_{\Omega,p}$,
so $R_\Omega(p)=r_{\Omega,p}(p)$. For $p_j\to p\in\Omega$ translate
the singular term and its cutoff together. The right hand sides
converge in $L^2$. The Dirichlet estimate gives
\[
 r_{\Omega,p_j}\longrightarrow r_{\Omega,p}\quad\text{in }
 W^{2m,2}(\Omega)\hookrightarrow C^0(\overline\Omega).
\]
Thus $R_\Omega(p_j)\to R_\Omega(p)$.

Choose $r$ below the tubular radius so that at every boundary point
there are interior and exterior tangent balls of radius $r$.
At the nearest point to $p$ let $a$ and $b$ be their respective
centers. Then $|p-a|=r-t$ and $|p-b|=r+t$. Inclusion of $B_r(a)$ in
$\Omega$ and \eqref{domainballgreen} give the lower bound.

For the upper bound invert in the exterior sphere. Put
\[
 \Phi(x)=b+\frac{r^2(x-b)}{|x-b|^2},\qquad D=\Phi(\Omega)\subset B_r(b).
\]
We have $G_\Omega(x,p)=G_D(\Phi(x),\Phi(p))$.
Indeed, in coordinates $s=\log(|x-b|/r)$, $\theta=(x-b)/|x-b|$,
iteration of the polar Laplacian gives
\[
 |x-b|^{2m}\Delta^m=
 \prod_{j=0}^{m-1}
 \left((\partial_s-2j)(\partial_s+n-2-2j)+\Delta_{S^{n-1}}\right).
\]
The factors commute. Reflection $s\mapsto-s$ interchanges factors
$j$ and $m-1-j$ since $n=2m$. Composition with $\Phi$ therefore
preserves polyharmonicity off the pole. All traces through order
$m-1$ vanish by the chain rule. The identity
\[
 |\Phi(x)-\Phi(p)|=\frac{r^2|x-p|}{|x-b|\,|p-b|}
\]
shows that the logarithmic singularities cancel with smooth
remainder. The difference solves the homogeneous Dirichlet problem
and hence vanishes. At the pole we obtain
\[
 \beta R_\Omega(p)=\beta R_D(\Phi(p))+n\log\frac{|p-b|^2}{r^2}.
\]
Use $R_D\le R_{B_r(b)}$ and $|\Phi(p)-b|=r^2/(r+t)$ in
\eqref{domainballgreen}. The upper bound is
$((r+t)^2-r^2)/r$. It implies $R_\Omega(p)\to-\infty$ uniformly
as $t\downarrow0$. Continuity gives the maximum.
\end{proof}

\subsection{A test at a prescribed point}

At $\alpha=0$ the exterior estimate in \cite[(5.16)]{DM}
contains a positive multiple of the squared $L^2$ norm of the
Green function. For the test below the inner region also contributes
at this order. Put
\[
 A(p)=K_m^*e^{\beta R_\Omega(p)},\quad W_p=\beta G_\Omega(\cdot,p),
 \quad b(t)=\phi_0(t)-I_0,\quad
 \gamma_m=m^2\sum_{k=m}^{2m-1}\frac1{k^2}.
\]
Recall $d\nu=Z^{-1}e^{2\phi_0-t}\,dt$ from Section \ref{secgeneralradial}.

\begin{proposition}[Expansion at a prescribed pole]\label{domaintrial}
Fix $p\in\Omega$ and $U=B_r(p)$ with $\overline U\subset\Omega$. Set
\[
 H_p=R_\Omega(p)-R_U(p),\qquad D_L=L+I_0-d+\beta H_p .
\]
There are $v_L\in H(\Omega)$ with $\|v_L\|_{H(\Omega)}=1$ and
$v_L\rightharpoonup0$ such that
\[
 (e^{\beta v_L^2}-1)\,dx\rightharpoonup A(p)\delta_p
 \quad\text{on }\overline\Omega .
\]
For the same family and every fixed integer $K\ge1$, as $L\to\infty$,
\begin{equation}\label{domaintrialfirst}
 \begin{aligned}
 J_\beta(v_L)&=|\Omega|+A(p)+\sum_{j=1}^K\frac{C_j(p)}{D_L^j}
                   +O_{p,r,K}(L^{-K-1}),\\
 C_j(p)&=\frac1{j!}\left(A(p)\int_{\mathbb R}b^{2j}\,d\nu
                  +\int_\Omega W_p^{2j}\,dx\right)>0,\qquad j\ge1.
 \end{aligned}
\end{equation}
In particular,
\[
 C_1(p)=\gamma_m A(p)+\beta^2\int_\Omega G_\Omega(x,p)^2\,dx .
\]
\end{proposition}

The physical radius of the core is $\rho_L=r e^{-L/n}$.
Since $\beta R_U(p)=n\log r-d$,
\[
 D_L=n\log(1/\rho_L)+I_0+\beta R_\Omega(p).
\]
Thus the coefficients in \eqref{domaintrialfirst} are independent
of the auxiliary radius $r$. At fixed $p,r$, writing the first
two corrections in powers of $L^{-1}$ gives
\[
 \frac{C_1(p)}{D_L}+\frac{C_2(p)}{D_L^2}
 =\frac{C_1(p)}L+
 \frac{C_2(p)-(I_0-d+\beta H_p)C_1(p)}{L^2}+O_{p,r}(L^{-3}).
\]
The expansion concerns this test family. Only the limiting
excess enters the upper bound for arbitrary weakly null sequences.

\begin{proof}
Extend $G_U(\cdot,p)$ by zero.
By Lemma \ref{domainregular},
\[
 h=G_\Omega(\cdot,p)-G_U(\cdot,p)\perp H(U),\qquad
 \|h\|_{H(\Omega)}^2=h(p)=H_p.
\]
In particular $h$ is smooth near $p$. Away from $p$ both Green
functions are bounded up to their respective boundaries, so $h$ is bounded.
Fix $p,r$ and the truncation order $K$.
Use $y_L,E_L$ from Proposition \ref{allradiallevel}. In $U$ set
\[
 s=-n\log(|x-p|/r),\qquad
 u_L(x)=\frac{y_L(s)}{\sqrt{\beta E_L}}.
\]
Extend $u_L$ by zero. Critical scaling gives $\|u_L\|_{H(\Omega)}=1$
and $u_L\rightharpoonup0$. Put
\[
 v_L=\frac{\sqrt{E_L}\,u_L+\sqrt\beta\,h}{\sqrt{E_L+\beta H_p}}.
\]
Orthogonality gives $\|v_L\|_{H(\Omega)}=1$.
By \eqref{trialradialenergy}, $E_L+\beta H_p=D_L+O(e^{-L/m})$.
Thus $\|v_L-u_L\|_{H(\Omega)}=O(L^{-1/2})$. With $y_L$ extended
by zero outside $U$, we have
\[
 \beta v_L^2=\frac{(y_L+\beta h)^2}{E_L+\beta H_p}.
\]

\medskip\noindent\textit{The region $|s-L|\le L/2$.}
Write $s=L+t$. Uniformly in the angular variable,
\[
 h(x)=H_p+O(e^{-L/(2n)}),\qquad
 y_L(L+t)+\beta h(x)=D_L+b(t)+O(e^{-L/(2n)})
\]
by \eqref{trialradialcore}. Since $|b(t)|\le |t|+C_m$,
\[
 \beta v_L^2-s
 =2\phi_0(t)-t-I_0-d+\beta H_p
   +\frac{b(t)^2}{D_L}+O(e^{-L/(2n)}).
\]
Let $d\sigma$ be normalized surface measure on the unit sphere.
Then $dx=|U|e^{-s}\,ds\,d\sigma$ in these coordinates.
For large $L$ and $|t|\le L/2$,
\[
 \frac{b(t)^2}{D_L}\le \tfrac34|t|+C,\qquad
 e^{2\phi_0(t)-t}\le e^{-|t|}.
\]
For $z\ge0$, Taylor's formula gives
\[
 0\le e^z-\sum_{j=0}^K\frac{z^j}{j!}\le\frac{z^{K+1}e^z}{(K+1)!}.
\]
With $z=b(t)^2/D_L$, the integral of the remainder against
$e^{2\phi_0-t}dt$ over $|t|\le L/2$ is at most
\[
 \frac{C_K}{L^{K+1}}\int_{\mathbb R}(1+|t|)^{2K+2}e^{-|t|/4}\,dt .
\]
The error in the exponent contributes $O(e^{-L/(2n)})$.
For $0\le j\le K$,
\[
 \int_{|t|>L/2}|b|^{2j}\,d\nu=O_K(L^{2j}e^{-L/2}).
\]
The volume of the inner region is at most $|U|e^{-L/2}$.
Since $\beta R_U(p)=n\log r-d$ and $|B|Z=2^{-n}|S^n|$,
\[
 |U|Ze^{-I_0-d+\beta H_p}=A(p).
\]
Consequently
\[
 \int_{\{|s-L|\le L/2\}}(e^{\beta v_L^2}-1)\,dx
 =A(p)\sum_{j=0}^K\frac{\int b^{2j}\,d\nu}{j!D_L^j}
   +O(L^{-K-1}).
\]

\medskip\noindent\textit{The remaining regions.}
For $s>3L/2$, $y_L(s)=L+O(1)$ and $\beta v_L^2\le L+C$.
This region contributes $O(e^{-L/2})$ to the excess.
Write
\[
 V_L=\Omega\setminus B_{r e^{-L/(2n)}}(p),\qquad z_L=\beta v_L^2 .
\]
For $0\le s<L/2$ we have
\[
 y_L(s)=s-\int_0^s f(\tau)\,d\tau+O(e^{-L/(2m)})
       =\beta G_U(x,p)+O(e^{-L/(2m)}).
\]
Indeed, by Boggio's formula the two main terms vanish at $s=0$
and have derivative $(1-e^{-s/m})^{m-1}$.
Since $u_L=0$ off $U$, uniformly on $V_L$,
\[
 z_L=\frac{(W_p+O(e^{-L/(2m)}))^2}{D_L+O(e^{-L/m})}.
\]
On $V_L\cap U$, $|W_p|\le s+C$, so
\[
 z_L\le3s/4+C,\qquad z_L^{K+1}e^{z_L-s}\le
             C_KL^{-K-1}(1+s)^{2K+2}e^{-s/4}.
\]
Off $U$, $z_L=O(L^{-1})$. Hence
$\int_{V_L} z_L^{K+1}e^{z_L}dx=O(L^{-K-1})$.
For $1\le j\le K$ the omitted moments satisfy
\[
 \int_{\Omega\setminus V_L}|W_p|^{2j}\,dx
 \le C\int_{L/2}^{\infty}(1+s)^{2j}e^{-s}\,ds
 =O(L^{2j}e^{-L/2}).
\]
All fixed powers of $W_p$ are integrable. The formula for $z_L$ gives
\[
 |D_L^jz_L^j-W_p^{2j}|
 \le C_K e^{-L/(2m)}(1+|W_p|^{2j})\quad\text{on }V_L .
\]
Taylor's formula therefore yields
\[
 \int_{V_L}(e^{z_L}-1)\,dx
 =\sum_{j=1}^K\frac{1}{j!D_L^j}\int_\Omega W_p^{2j}\,dx+O(L^{-K-1}).
\]
Adding the three integrals proves \eqref{domaintrialfirst}.
The inner region shrinks to $p$ and the excess outside it tends to zero.
This proves the measure limit.

\medskip\noindent\textit{Moments of the radial profile.}
To evaluate the moments, set $x=e^{t/m}/(1+e^{t/m})$.
Then $\phi_0=m\log x$ and
$d\nu=x^{m-1}(1-x)^{m-1}dx/\mathrm B(m,m)$. For $|z|<1/2$,
\[
 \int e^{z\phi_0}\,d\nu
 =\frac{\mathrm B(m+mz,m)}{\mathrm B(m,m)}
 =\prod_{k=m}^{2m-1}\frac{k}{k+mz}.
\]
The logarithmic derivative at zero equals $I_0$.
Expanding the logarithm after centering gives
\[
 \log\int e^{zb}\,d\nu
 =\sum_{j=2}^\infty\frac{(-mz)^j}{j}\sum_{k=m}^{2m-1} k^{-j}.
\]
Exponentiation yields
\[
 \int b^2\,d\nu=\gamma_m,\qquad
 \int b^4\,d\nu=3\gamma_m^2+6m^4\sum_{k=m}^{2m-1}k^{-4}.
\]
The second moment yields $C_1(p)$. The fourth gives
\[
 2C_2(p)=A(p)\left(3\gamma_m^2+
 6m^4\sum_{k=m}^{2m-1} k^{-4}\right)
 +\beta^4\int_\Omega G_\Omega(x,p)^4\,dx .
\]
Since $b$ is nonconstant and $A(p)>0$, all $C_j(p)$ are positive.
\end{proof}

\medskip\noindent\textit{The center of the four-dimensional unit ball.}
Take $m=2$, $\Omega=B^4$, $p=0$ and $0<r<1$. Then
\[
 A(0)=|B^4|e^{-1/3}/3,\qquad
 \int b^2\,d\nu=\frac{13}{9},\qquad \int b^4\,d\nu=\frac{121}{9}.
\]
Put $s=-4\log|x|$ on the whole ball. Boggio's formula gives
$W_0=s-2+2e^{-s/2}$ and $dx/|B^4|=e^{-s}ds\,d\sigma$.
Expand the powers of $W_0$ and use
$\int_0^\infty s^k e^{-\alpha s}ds=k!/\alpha^{k+1}$ for $\alpha>0$.
This gives
\[
 \begin{aligned}
 \frac{1}{|B^4|}\int_{B^4}W_0^2\,dx
 &=2-\frac{32}{9}+2=\frac49,\\
 \frac{1}{|B^4|}\int_{B^4}W_0^4\,dx
 &=8-\frac{512}{27}+30-\frac{512}{25}+\frac{16}{3}
 =\frac{2626}{675}.
 \end{aligned}
\]
Hence
\[
 C_1(0)=\frac{13A(0)+4|B^4|}{9},\qquad
 2C_2(0)=\frac{121A(0)}9+\frac{2626|B^4|}{675}.
\]

\begin{proof}[Proof of Theorem \ref{domainlevel}]
Take any weakly null sequence in the unit ball of $H(\Omega)$.
Along a subsequence with nonzero limiting excess measure, write
$\xi_j\rightharpoonup c\delta_p$ by Lemma \ref{domainsingleheight}. 
Suppose $p\in\partial\Omega$. Fix a ball $D$ containing $\overline\Omega$.
For the exterior unit normal $\nu_p$ and small $\rho>0$ put
\[
 E_\rho=B_\rho(p+2\rho\nu_p)\subset D\setminus\overline\Omega,\qquad
 h=w_{E_\rho}.
\]
Then $h$ is smooth near $p$. For $u\in H(\Omega)$,
$\langle h,u\rangle_{H(D)}=|E_\rho|^{-1}\int_{E_\rho}u=0$.
Since $\rho\le |y-p|\le3\rho$ on $E_\rho$, the Green expansion
at the interior point $p$ of $D$ and \eqref{domainmean} give
\[
 h(p)=\frac n\beta\log(1/\rho)+O(1),\qquad
 d_h\le\frac n\beta\log(1/\rho)+O(1).
\]
Apply \eqref{domainlower} at fixed $\rho$ and pass to the limit in $j$.
For some $c'>0$ independent of $\rho$,
\[
 C_0(D)-|D|\ge c\exp\{\beta(2h(p)-d_h)\}\ge c'\rho^{-n}.
\]
Letting $\rho\downarrow0$ contradicts Adams' inequality on $D$.
Hence $p\in\Omega$.

Since $|B|Z=2^{-n}|S^n|$
by polar integration, Theorem \ref{allballlevel} and
\eqref{domainballgreen} give, for any $R>0$,
\begin{equation}\label{domaincenter}
 C_0(B_R(p))-|B_R(p)|
 =R^n |B|Z e^{-I_0-d}=K_m^*e^{\beta R_{B_R(p)}(p)} .
\end{equation}
Take $D=B_R(p)$ containing $\overline\Omega$ and use the correction
in Lemma \ref{domainregular}. Equations \eqref{domainlower} and
\eqref{domaincenter} give
\[
 c\,e^{\beta(R_D(p)-R_\Omega(p))}
 \le C_0(D)-|D|=K_m^*e^{\beta R_D(p)}.
\]
This proves the upper bound $c\le K_m^*e^{\beta R_\Omega(p)}$.

The sequence in Proposition \ref{domaintrial} attains the bound
in the limit at each $p\in\Omega$. In particular, on the unit ball the sharp excess is
$|B|Z e^{-I_0-d}(1-|p|^2)^n$.

Proposition \ref{domainboundary} gives the asserted asymptotic for
the sharp excess. Choose $p_0$ maximizing $R_\Omega$. For any weakly
null sequence take a subsequence along which the integral tends to its
upper limit and the excess measures converge. The upper bound just
proved and the recovery sequence at $p_0$ give
\[
 C_0(\Omega)-|\Omega|=K_m^*e^{\beta R_\Omega(p_0)}.
\]
If a weakly null sequence in $X$ satisfies $J_\beta(u_j)\to C_0(\Omega)$,
each subsequential concentration point maximizes $R_\Omega$.

At $p_0$ fix the interior ball once and for all. Since
$D_L=L+O(1)$ and $C_1(p_0)\ge\gamma_m A(p_0)>0$,
\eqref{domaintrialfirst} gives, for large $L$,
\[
 S_\beta\ge J_\beta(v_L)\ge C_0(\Omega)
             +\frac{\gamma_m A(p_0)}{2L}>C_0(\Omega).
\]
Lemma \ref{endpointcompactall} now gives compactness for maximizing sequences, also for varying
exponents tending to $\beta_m$. For exact extremals it gives the
uniform $L^\infty$ bound and subsequential convergence of the multipliers.
Proposition \ref{global} proves the finite-power estimate.
\end{proof}

\begin{remark}
The threshold in \cite[equation (4.36) and Proposition 5.3]{DM}
at $\alpha=0$ is
$|\Omega|+2^{-n}|S^n|\exp(\beta(R_\Omega(p_0)-I_m))$.
Indeed, $\eta_0(y)=-(m/\beta)\log(1+|y|^2/4)$ and
$I_m=|S^n|^{-1}\int_{\mathbb R^n}\eta_0e^{2\beta\eta_0}\,dy$.
Taking $x=(1+|y|^2/4)^{-1}$ gives
\[
 \beta I_m=\frac m{\mathrm B(m,m)}
 \int_0^1x^{m-1}(1-x)^{m-1}\log x\,dx=I_0 .
\]
Theorem \ref{domainlevel} identifies this threshold with the
supremum over all weakly null sequences in $X$.
\end{remark}

\section*{Data availability}
No datasets were generated or analyzed in this study.

\section*{Declaration of generative AI and AI-assisted technologies in the manuscript preparation process}
During the preparation of this manuscript, the authors used ChatGPT (OpenAI) to improve the clarity of the exposition.
They also used it to check proof steps and to assist with the expansion
to arbitrary fixed order in Proposition \ref{domaintrial}.
The authors reviewed and edited all suggested changes and take full responsibility for the content of the manuscript.

\end{document}